\documentclass[a4paper,11pt]{article}
\usepackage[T1]{fontenc}
\usepackage{lmodern}
\usepackage[margin=25mm,headheight=15pt]{geometry}
\usepackage{amsmath,amssymb,amsthm,booktabs,tikz,graphicx,placeins,tabularx}
\usepackage[title]{appendix}
\usepackage{caption}
\newcolumntype{Y}{>{\centering\arraybackslash}X}

\usepackage{needspace}
\usepackage{microtype}
\usetikzlibrary{calc}
\definecolor{chainfill}{HTML}{BCD1DA}
\definecolor{stripfill}{HTML}{FBE9CE}
\definecolor{periodborder}{HTML}{881124}
\definecolor{residualoutline}{HTML}{101C70}
\definecolor{tilefillC}{HTML}{D2E0E8}
\definecolor{tilefillP}{HTML}{F4E7D4}
\definecolor{tileedge}{HTML}{485158}
\tikzset{input period cell/.style={draw=periodborder,line width=1.32pt,
  dash pattern=on 7pt off 3pt,line cap=butt}}
\renewcommand{\arraystretch}{1.25}
\IfFileExists{hyperref.sty}{\usepackage[hidelinks]{hyperref}}{\usepackage{url}}
\newtheoremstyle{papertheorem}
  {\topsep}{\topsep}{\itshape}{}{\bfseries}{.}{.5em}
  {\thmname{#1}\thmnumber{ #2}\thmnote{\enspace #3}}
\theoremstyle{papertheorem}
\newtheorem{theorem}{Theorem}[section]
\newtheorem{lemma}[theorem]{Lemma}
\newtheorem{proposition}[theorem]{Proposition}

\newcommand{\Var}{\operatorname{Var}}
\newcommand{\Cov}{\operatorname{Cov}}

\title{The Full Wallpaper Groups of Doubly Periodic Mixed Cairo--Prismatic Tilings}
\author{Jie Zhu, Erxiao Wang\thanks{Corresponding author. \texttt{wang.eric@zjnu.edu.cn}. This work was supported by the National Natural Science Foundation of China (NSFC--RGC Project No.~12361161603).}\\[0.5em]\normalsize Zhejiang Normal University}
\date{November 20, 2026}
\ifdefined\hypersetup
  \hypersetup{pdfauthor={Jie Zhu and Erxiao Wang},pdftitle={The Full Wallpaper Groups of Doubly Periodic Mixed Cairo–Prismatic Tilings}}
\else
  \ifdefined\pdfextension
    \pdfextension info{
      /Author (Jie Zhu and Erxiao Wang)
      /Title <FEFF005400680065002000460075006C006C002000570061006C006C00700061007000650072002000470072006F0075007000730020006F006600200044006F00750062006C007900200050006500720069006F0064006900630020004D006900780065006400200043006100690072006F20130050007200690073006D0061007400690063002000540069006C0069006E00670073>
    }
  \fi
\fi

\begin{document}
\maketitle

\begin{abstract}
The full wallpaper groups of uncolored doubly periodic tilings using both standard equal-area Cairo and prismatic pentagons are exactly $p1$, $p2$, $pg$, $pgg$, $cm$, $cmm$, $p4$, and $p4g$. We use height-field rigidity for the incenter dual to reduce the problem to binary matrices and periodic words, derive a centering translation from the sorting period for the reflection case, and give exact constructions for all eight groups. A facewise criterion identifies the honeycomb edge labelings that reconstruct tilings with two squares and three triangles at each vertex, and these labelings form a union of at most $12^h$ affine families on an $h$-face quotient. We exhibit a mixed tiling whose restricted dual, taken modulo the tiling's full translation lattice, yields a seven-face quotient absent from the list of Soto S\'anchez (2020).

\end{abstract}

\section{Introduction}
\begin{figure}[htbp]
\centering
\resizebox{.60\linewidth}{!}{\begingroup%
\definecolor{protoCairo}{HTML}{FBE03F}%
\definecolor{protoPrismatic}{HTML}{F89A39}%
\definecolor{protoShort}{HTML}{ED1C24}%
\definecolor{protoMiddle}{HTML}{09A14A}%
\definecolor{protoLong}{HTML}{7E3F98}%
\definecolor{protoVertex}{HTML}{221F1F}%
\begin{tikzpicture}[x=17mm,y=17mm,font=\scriptsize,
  proto edge/.style={line width=1.65pt,line cap=round,line join=round}]
  \path[use as bounding box] (-1.56,-.13) rectangle (4.01,2.36103);
  \pgfmathsetmacro{\protoInvRoot}{1/sqrt(3)}
  \pgfmathsetmacro{\protoApex}{1+2*\protoInvRoot}
  \pgfmathsetmacro{\protoWing}{(1+sqrt(3))/2}
  \pgfmathsetmacro{\protoShoulder}{1+\protoInvRoot}
  \pgfmathsetmacro{\protoOffset}{\protoWing+1.50}

  \coordinate (proto-cbl) at (-\protoInvRoot,0);
  \coordinate (proto-cbr) at (\protoInvRoot,0);
  \coordinate (proto-cr) at (\protoWing,\protoWing);
  \coordinate (proto-ct) at (0,\protoApex);
  \coordinate (proto-cl) at (-\protoWing,\protoWing);
  \fill[protoCairo] (proto-cbl)--(proto-cbr)--(proto-cr)--(proto-ct)--(proto-cl)--cycle;
  \draw[proto edge,protoMiddle] (proto-cbr)--(proto-cr)--(proto-ct)--(proto-cl)--(proto-cbl);
  \draw[proto edge,protoShort] (proto-cbl)--(proto-cbr);
  \foreach \vertex in {proto-cbl,proto-cbr,proto-cr,proto-ct,proto-cl}
    \fill[protoVertex] (\vertex) circle[radius=1.1pt];
  \node at (0,{\protoApex-.30}) {$120^\circ$};
  \node at ({-\protoWing+.25},{\protoWing-.05}) {$90^\circ$};
  \node at ({\protoWing-.25},{\protoWing-.05}) {$90^\circ$};
  \node at (-.47,.16) {$120^\circ$};
  \node at (.47,.16) {$120^\circ$};

  \begin{scope}[shift={(\protoOffset,0)}]
    \coordinate (proto-pbl) at (-1,0);
    \coordinate (proto-pbr) at (1,0);
    \coordinate (proto-pr) at (1,\protoShoulder);
    \coordinate (proto-pt) at (0,\protoApex);
    \coordinate (proto-pl) at (-1,\protoShoulder);
    \fill[protoPrismatic] (proto-pbl)--(proto-pbr)--(proto-pr)--(proto-pt)--(proto-pl)--cycle;
    \draw[proto edge,protoMiddle] (proto-pbl)--(proto-pl) (proto-pbr)--(proto-pr);
    \draw[proto edge,protoShort] (proto-pl)--(proto-pt)--(proto-pr);
    \draw[proto edge,protoLong] (proto-pbl)--(proto-pbr);
    \foreach \vertex in {proto-pbl,proto-pbr,proto-pr,proto-pt,proto-pl}
      \fill[protoVertex] (\vertex) circle[radius=1.1pt];
    \node at (0,{\protoApex-.23}) {$120^\circ$};
    \node at (-.76,{\protoShoulder-.06}) {$120^\circ$};
    \node at (.76,{\protoShoulder-.06}) {$120^\circ$};
    \node at (-.80,.16) {$90^\circ$};
    \node at (.80,.16) {$90^\circ$};
  \end{scope}
\end{tikzpicture}%
\endgroup%
}
\caption{Cairo tile (C) and prismatic tile (P).}
\label{fig:prototiles}
\end{figure}
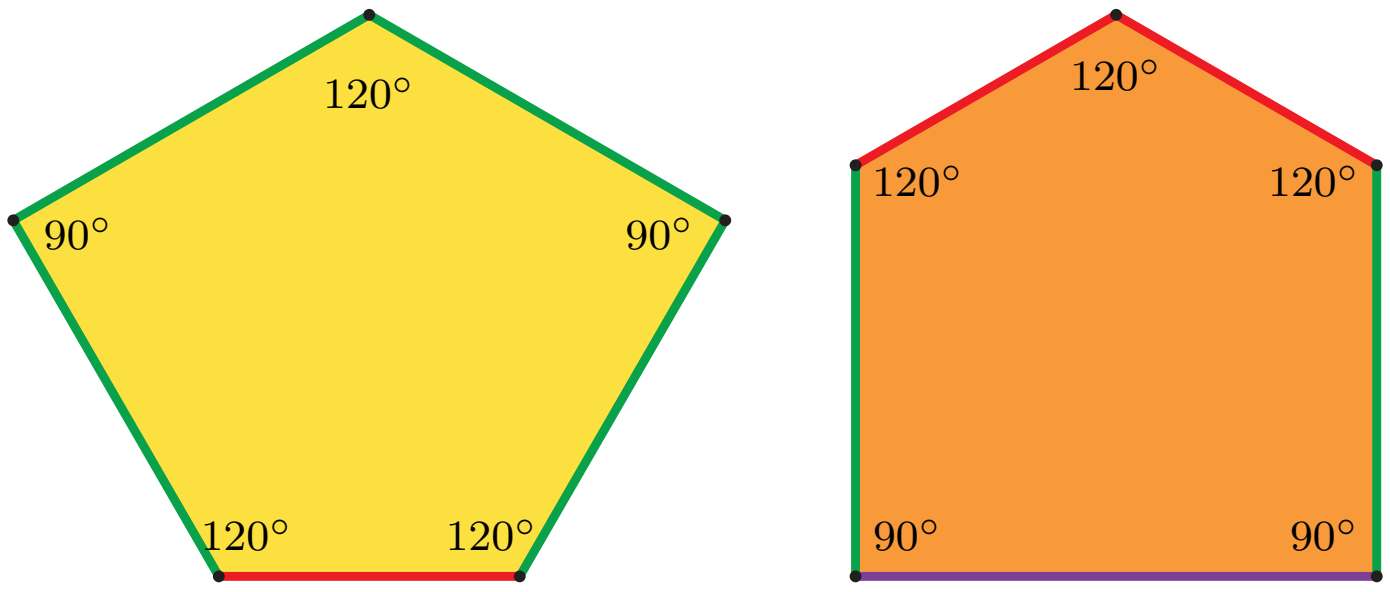

Which wallpaper groups occur as the full symmetry groups of mixed tilings by Cairo and prismatic pentagons? Chung et al.~\cite{chung2012} asked this question, later posed by Adams~\cite{adams} in \emph{The Tiling Book}. At equal area, the two prototiles have the same perimeter and can occur together in a perimeter-minimizing tiling by unit-area convex pentagons~\cite{chung2012}. Each standard prototile is a convex pentagon circumscribed about a circle, with two right angles and three angles of $120^\circ$. The right angles are adjacent in the prismatic pentagon (P) and nonadjacent in the Cairo pentagon (C), as shown in Figure~\ref{fig:prototiles}.

We consider uncolored tilings and allow rotated and reflected copies of either prototile. A tiling is \emph{mixed} if both types occur. Its full symmetry group consists of all Euclidean isometries preserving the tiling~\cite{adams}. We call a tiling \emph{periodic}, or \emph{doubly periodic}, if its translations form a rank-two lattice. Its full symmetry group is then a wallpaper group, of which there are seventeen types up to affine conjugacy. We follow the wallpaper-group notation of Adams~\cite{adams}.

Shah and Sordo Vieira reported classifying doubly periodic mixed Cairo--Prismatic tilings by wallpaper group in a conference abstract~\cite{shahvieira2011}. The abstract leaves the list of groups and the proof unspecified.
Berry et al.~\cite{berry} collected known realizations of $p1$, $p2$, $p4$, $p4g$, and $cmm$. For edge-to-edge tilings they used local angle constraints to exclude $p6$ and $p6m$, and the geometry of prismatic chains to exclude $p3$, $p3m1$, and $p31m$. We recover all five exclusions from the faithful action of the symmetry group on a coarse checkerboard. This action also leads to a matrix criterion for the full symmetry group in the nondegenerate case. Adams~\cite{adams} posed the exclusion of $p4m$ as an exercise.

An \emph{HS tiling} is an edge-to-edge tiling by unit squares and unit equilateral triangles with two squares and three triangles at each vertex. The squares are adjacent at Roth's $H$-vertices (P-type) and nonadjacent at his $S$-vertices (C-type). Either vertex type may occur alone. An HS tiling is \emph{mixed} if both vertex types occur. Roth~\cite{roth} obtained $p1$, $p2$, $pg$, and $pgg$ for mixed HS strip tilings by encoding them as binary necklaces. Section~\ref{sec:exclusion} derives the strip case from the height fields and treats the remaining tilings. Prasetyo~\cite{prasetyo} presented \emph{Pengubinan Cairo-Prismatic PMG} at SENDIKA 2017. The prototile and symmetry conventions behind \emph{PMG} in that work remain to be verified.

\begin{samepage}
\begin{theorem}[Classification of the full wallpaper groups]\label{main}
The wallpaper groups that occur as full symmetry groups of doubly periodic mixed tilings by the standard equal-area C and P pentagons are exactly
\[
 \boxed{p1,\ p2,\ pg,\ pgg,\ cm,\ cmm,\ p4,\ p4g.}
\]
\end{theorem}
\end{samepage}

Under the duality of Lemma~\ref{reduction}, Roth's strip tilings together with the examples listed by Berry et al.\ account for seven of these eight groups. We construct a mixed tiling with full group $cm$ and prove that the list is exhaustive.

Section~\ref{sec:preliminaries} proves that mixed tilings are edge-to-edge and passes to the normalized incenter dual, whose full symmetry group is conjugate by a similarity to that of the original tiling. Connelly and Dickinson~\cite{connelly} used the convexity of triangle components and the parallelograms formed by adjacent rhombi to study deformations of triangle--rhombus tilings, under a hypothesis excluding infinite strips. In Lemma~\ref{grid}, periodicity and the presence of a C-type vertex force the square and triangle components of the HS tiling to be finite. Merging these quadrilateral components and suppressing straight-angle vertices yields the coarse checkerboard.

Section~\ref{sec:coupling} uses the unit-width conditions on black faces and the coupled unit-edge conditions on white faces to show that one of the two height fields is constant. In the nondegenerate case, a reflection forces the binary matrix to have density one half, and the sorting period then gives a centering translation (Section~\ref{sec:exclusion}). For fixed parameters, Theorem~\ref{inverse} gives an explicit bijection between periodic sorting states and admissible binary matrices with labeled rows and columns on the prescribed period cell, and hence a closed formula for their number.

Soto S\'anchez~\cite{soto} reconstructed periodic square--triangle tilings from honeycomb edge labels satisfying face closure. He used a Hilbert basis to generate these labelings and interpreted certain generators as label increments along closed geodesics. Section~\ref{sec:honeycomb} proves this reconstruction for finite-index translation quotients of the honeycomb, allowing self-identifications on face boundaries, and uses Soto S\'anchez's area formula to derive a facewise HS criterion and tile-count formulas. For an $h$-face quotient, the HS labelings form a union of at most $12^h$ affine families, each with disjoint parameter supports along parallel paths. Using the enumeration of hexagonal sublattices~\cite{bsw}, we show that Soto S\'anchez's seven-face list omits Heawood's torus map~\cite{coxeter}. We realize this map as the restricted-dual quotient of a mixed tiling by its full translation lattice.

\section{Basic Facts}\label{sec:preliminaries}
\begin{lemma}\label{reduction}
Every mixed tiling by the standard equal-area Cairo and prismatic pentagons is edge-to-edge. Its normalized incenter dual is an HS tiling in which prismatic and Cairo tiles correspond to P-type and C-type vertices, respectively. The full symmetry groups are conjugate by the similarity used to normalize the dual edge length.
\end{lemma}
\begin{proof}
The area of either prototile with inradius $r$ is $r^2(2+\sqrt3)$, so the equal-area normalization gives a common positive inradius $r$. The tiles have bounded diameters and the interiors of their inscribed disks are pairwise disjoint, so every compact set meets only finitely many tiles. The edge lengths, classified by the angles at their endpoints, are
\[
 a=\frac{2r}{\sqrt3},\quad b=r+\frac r{\sqrt3},\quad c=2r,
 \qquad a<b<c.
\]
Let $x,y,z$ count, respectively, the right, $120^\circ$, and straight angles incident at a point. At a point that is a corner of some tile, the equation $3x+4y+6z=12$ allows only three $120^\circ$ angles, four right angles, or one straight angle and two right angles. In particular, a $120^\circ$ corner cannot lie in the relative interior of an edge.

Every edge of length $a$ or $b$ has a $120^\circ$ endpoint. At that endpoint the tile across the edge also has a $120^\circ$ angle, and its edge along the common ray has length $a$ or $b$. If the lengths differed, the shorter edge would have length $a$, placing its other $120^\circ$ endpoint in the interior of the longer edge. Thus every edge of length $a$ or $b$ is matched in full.

The only possible mismatch is therefore along a prismatic base of length $c=2r$. At a T-junction in its interior, two right angles meet the base from the opposite side. Both edges along the seam on that side have length $c$, since shorter edges match in full. In coordinates along the seam, the endpoints so far constructed on the two sides lie in distinct cosets of $c\mathbb Z$. In either direction, the next endpoint therefore lies in the interior of the opposite base. At this new T-junction the base ending there must be followed by another base of length $c$, preserving the endpoint coset. Iteration in both directions gives a complete straight seam of prismatic bases.

On either side of the seam, each indentation is a $120^\circ$ gap bounded by two $a$-edges. Both edges match in full, so the prismatic-gap argument of Berry et al.~\cite{berry} forces an inverted prismatic tile in each gap (Figure~\ref{fig:prismatic-seam}). Together the two rows form a strip bounded by parallel lines of $c$-edges. Along the new boundary only prismatic bases can abut these edges, whether or not their endpoints coincide. Iterating on both sides fills the plane with prismatic tiles, contrary to mixedness.

\par\smallskip\noindent\begin{minipage}{\linewidth}\centering
\resizebox{.53\linewidth}{!}{\begin{tikzpicture}[x=.88cm,y=.88cm,line join=round,font=\small]
\pgfmathsetmacro{\seamRise}{1/sqrt(3)}
\pgfmathsetmacro{\seamWall}{1+\seamRise}
\pgfmathsetmacro{\seamShoulder}{\seamWall+\seamRise}
\pgfmathsetmacro{\seamHeight}{2*\seamWall+\seamRise}
\tikzset{seam tile/.style={draw=black!80,line width=.55pt}}
\begin{scope}
  \clip (-.35,-.55) rectangle (5.65,{\seamHeight+.08});
  \foreach \k in {-1,...,2}{
    \begin{scope}[shift={({2*\k},0)}]
      \draw[seam tile,fill=orange!9]
        (0,0)--(2,0)--(2,\seamWall)--(1,\seamShoulder)--(0,\seamWall)--cycle;
      \draw[seam tile,fill=orange!9]
        (1,0)--(3,0)--(3,{-\seamWall})--(2,{-\seamShoulder})
        --(1,{-\seamWall})--cycle;
      \draw[seam tile,fill=orange!22]
        (1,\seamHeight)--(3,\seamHeight)--(3,\seamShoulder)
        --(2,\seamWall)--(1,\seamShoulder)--cycle;
    \end{scope}
  }
  \draw[black,line width=.8pt] (-.4,0)--(5.7,0);
  \node at (2,{\seamHeight-.82}) {forced \(P\)};
\end{scope}
\draw[black!55,thin] (5.67,0)--(6.06,0);
\node[anchor=west,inner sep=1.5pt] at (6.08,0) {offset seam};
\draw[black!55,thin] (5.67,\seamHeight)--(6.06,\seamHeight);
\node[anchor=west,inner sep=1.5pt] at (6.08,\seamHeight) {next bases};
\end{tikzpicture}}

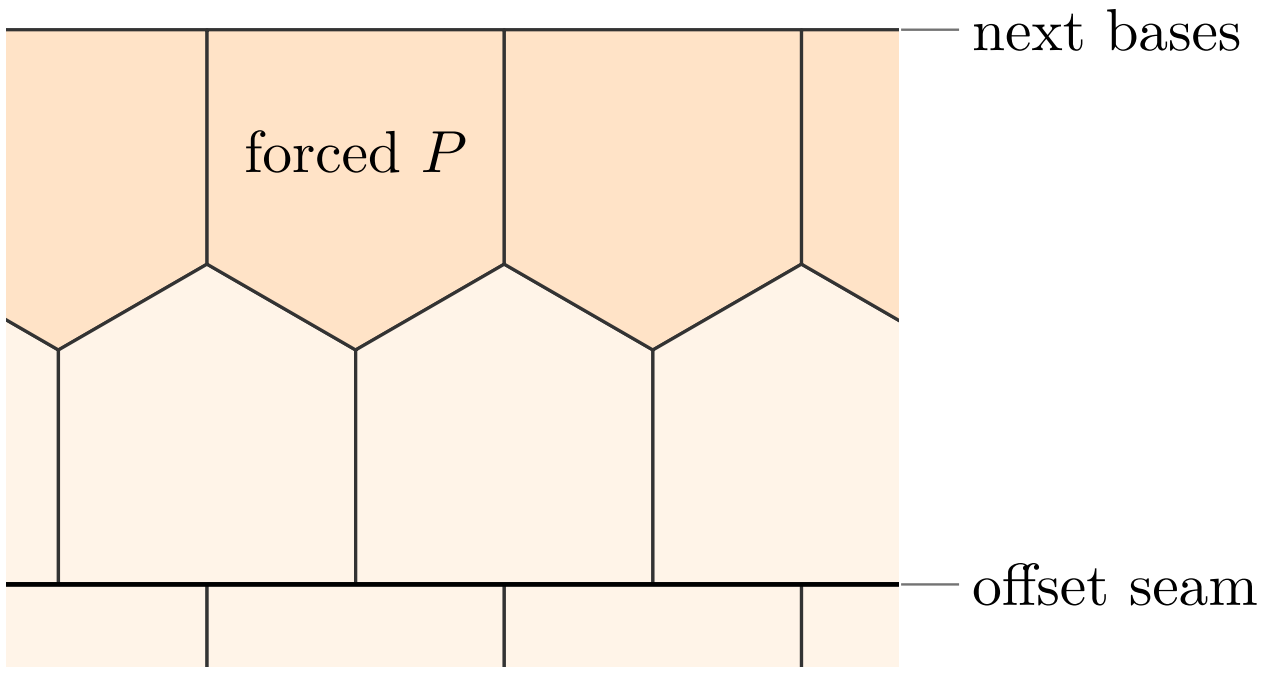
\captionof{figure}{An offset prismatic base seam and the forced strip}
\label{fig:prismatic-seam}
\end{minipage}\par\smallskip

Now join the incenters of tiles sharing an edge. At a corner of angle $\theta$, the point of tangency is at distance $r\cot\bigl(\frac{\theta}{2}\bigr)$ from the corner along either incident edge. The angles at each endpoint of a shared edge agree, so the contact points coincide and the incenters are $2r$ apart. Where three obtuse angles meet, the corresponding incenters form an equilateral triangle. Where four right angles meet, the incenters form a square. Coverage follows by subdividing each original tile into triangles using its incenter, its vertices, and its points of tangency. Conversely, joining the centers of the regular polygons recovers the two standard pentagons shown in Figure~\ref{fig:vertex-stars}, where $S$ denotes a square and $T$ a triangle. Both constructions commute with isometries, so the unscaled dual has the same full symmetry group. Rescaling its edge length from $2r$ to one conjugates this group by the normalizing similarity.
\end{proof}

\noindent\begin{minipage}{\linewidth}\centering
\resizebox{.52\linewidth}{!}{\begin{tikzpicture}[x=1.72cm,y=1.72cm,line join=round]
\tikzset{square face/.style={draw,fill=chainfill},triangle face/.style={draw,fill=stripfill}}
\begin{scope}
  \draw[square face] (0,0)--(0:1)--(45:{sqrt(2)})--(90:1)--cycle;
  \draw[triangle face] (0,0)--(90:1)--(150:1)--cycle;
  \draw[triangle face] (0,0)--(150:1)--(210:1)--cycle;
  \draw[square face] (0,0)--(210:1)--(255:{sqrt(2)})--(300:1)--cycle;
  \draw[triangle face] (0,0)--(300:1)--(360:1)--cycle;
  \draw[teal!75!black,very thick] (45:{sqrt(2)/2})--(120:{sqrt(3)/3})--(180:{sqrt(3)/3})--(255:{sqrt(2)/2})--(330:{sqrt(3)/3})--cycle;
  \fill (0,0) circle[radius=1.1pt];
  \node at (0,-1.62) {C-type vertex \(S\,TT\,S\,T\)};
\end{scope}
\begin{scope}[xshift=5cm]
  \draw[square face] (0,0)--(0:1)--(45:{sqrt(2)})--(90:1)--cycle;
  \draw[square face] (0,0)--(90:1)--(135:{sqrt(2)})--(180:1)--cycle;
  \draw[triangle face] (0,0)--(180:1)--(240:1)--cycle;
  \draw[triangle face] (0,0)--(240:1)--(300:1)--cycle;
  \draw[triangle face] (0,0)--(300:1)--(360:1)--cycle;
  \draw[teal!75!black,very thick] (45:{sqrt(2)/2})--(135:{sqrt(2)/2})--(210:{sqrt(3)/3})--(270:{sqrt(3)/3})--(330:{sqrt(3)/3})--cycle;
  \fill (0,0) circle[radius=1.1pt];
  \node at (0,-1.62) {P-type vertex \(SS\,TTT\)};
\end{scope}
\end{tikzpicture}}
\captionof{figure}{HS vertex stars and their dual pentagons}
\label{fig:vertex-stars}
\end{minipage}\par\medskip

\begin{samepage}
\begin{lemma}\label{grid}
In a periodic HS tiling containing a C-type vertex, every edge-connected component of squares is a finite straight chain forming a $1\times m$ rectangle. Every edge-connected component of triangles is a finite straight zigzag strip containing at least two triangles. Merging each component and suppressing straight-angle vertices gives a combinatorial square grid with a checkerboard coloring. The black faces are rectangles formed by square chains, and the white faces are quadrilaterals formed by triangular strips.
\end{lemma}
\end{samepage}
\begin{proof}
\emph{Local component shapes.} If a square shares two adjacent edges with other squares, three squares meet at their common endpoint, a contradiction. Hence every edge-connected component of squares is a straight chain, and each finite chain is a $1\times m$ rectangle.

All faces in a triangular component lie in a single unit triangular lattice, since triangles sharing an edge are reflections of one another in that edge. If a triangle has a triangular neighbor across each edge, three triangles already meet at each of its vertices. None of the three neighbors can then connect to another triangle across a further edge. The component thus consists of exactly four unit triangles and has the shape of an equilateral triangle of side length two.

Apart from this branching case, the edge-adjacency graph of the triangles has maximum degree two. Along a nonbacktracking walk in the honeycomb graph of triangle centroids, the signed turning angles are $\pm60^\circ$. Two successive turns of the same sign would place four successive triangles around a single lattice point, where only three triangles can meet. The turns must therefore alternate, so any such walk with at least two steps uses just two directions $60^\circ$ apart. The scalar projections of successive centroids onto the forward bisector of these directions increase strictly, ruling out cycles. Each component is consequently a straight zigzag strip that is finite, infinite in one direction, or infinite in both directions.

Along the two parallel boundaries of a zigzag, successive triangles contribute unit edges alternately. A strip of $2k$ triangles is therefore a parallelogram with side lengths $k$ and $1$. A strip of $2k+1$ triangles with $k\ge1$ is an isosceles trapezoid with bases $k,k+1$ and unit legs (Figure~\ref{fig:components}). Together with the single triangle and the four-triangle branching case, this exhausts the finite triangular components, all of which are convex.

\par\smallskip\noindent\begin{minipage}{\linewidth}\centering
\resizebox{.82\linewidth}{!}{\begin{tikzpicture}[x=1.52cm,y=1.52cm,line join=round]
\def\htri{sqrt(3)/2}
\begin{scope}
  \fill[chainfill] (0,0) rectangle (2,1);
  \draw[thin] (1,0)--(1,1);
  \draw[thick] (0,0) rectangle (2,1);
  \node[font=\small] at (1,-.32) {Square chain};
\end{scope}
\begin{scope}[xshift=4.05cm]
  \fill[stripfill] (0,0)--(2,0)--(2.5,{\htri})--(.5,{\htri})--cycle;
  \draw[thin] (.5,{\htri})--(1,0)--(1.5,{\htri})--(2,0);
  \draw[thick] (0,0)--(2,0)--(2.5,{\htri})--(.5,{\htri})--cycle;
  \node[font=\small] at (1.25,-.32) {Even number of triangles};
\end{scope}
\begin{scope}[xshift=8.95cm]
  \fill[stripfill] (0,0)--(3,0)--(2.5,{\htri})--(.5,{\htri})--cycle;
  \draw[thin] (.5,{\htri})--(1,0)--(1.5,{\htri})--(2,0)--(2.5,{\htri});
  \draw[thick] (0,0)--(3,0)--(2.5,{\htri})--(.5,{\htri})--cycle;
  \node[font=\small] at (1.5,-.32) {Odd number of triangles};
\end{scope}
\end{tikzpicture}}

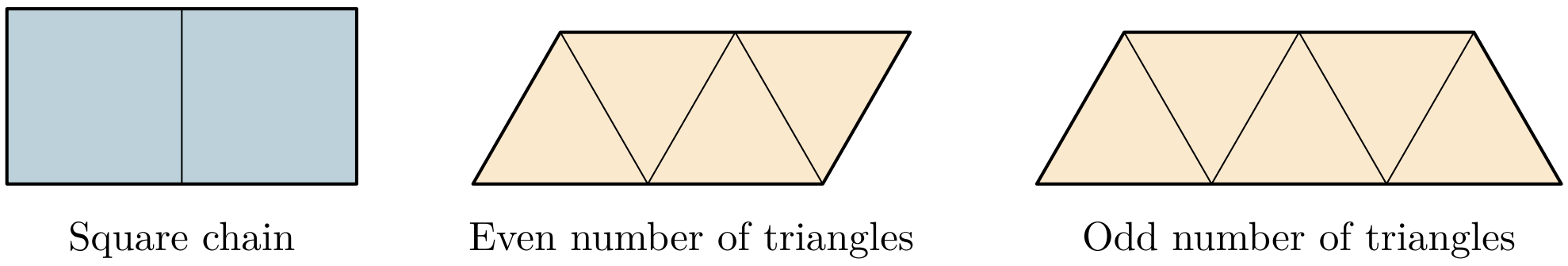
\captionof{figure}{A square chain and two triangular strips}
\label{fig:components}
\end{minipage}\par\smallskip

\emph{Excluding infinite components.} The long boundary of an infinite triangular strip must abut squares. At a boundary vertex where three successive triangles meet, the adjacent squares share an edge. This yields a ray of squares. Any infinite square component also contains such a ray. The centers along the ray have the form $c+ne$ for $n\ge0$. There are only finitely many square orbits under the chosen period lattice, so the difference $de$ of two centers is a nonzero translation period for some positive integer $d$. Applying the translation by $-de$ repeatedly to the ray yields a complete two-sided row of squares in the tiling.

At every boundary vertex of the row, two squares already occupy an angle of $180^\circ$. The remaining angle is filled by three successive triangles, forcing the adjacent triangular strip. Its opposite boundary in turn forces another complete row of squares. Repeating the construction on both sides covers the plane, with every vertex of type $P$. This contradicts the existence of a C-type vertex. Thus every square component and every triangular component is finite.

\emph{Counting corner incidences.} The cyclic star at a P-type vertex is $SS\,TTT$. After merging components, each of the two components occupies a straight angle, so the vertex can be suppressed. At a C-type vertex the cyclic star is $S\,TT\,S\,T$. Two square components occupy right angles, and two triangular components occupy angles of $120^\circ$ and $60^\circ$, respectively. These components are distinct, since one convex polygon cannot occupy two sectors at a point with another face between them.

Every C-type vertex therefore pairs one $60^\circ$ corner of a triangular component with a $120^\circ$ corner of another. All nonstraight corners of triangular components occur at C-type vertices. Each quadrilateral strip has two corners of each angle. A component with one or four triangles has three $60^\circ$ corners. In the four-triangle equilateral component, the midpoint of each side is a straight-angle point and contributes no corner. If $c_1,c_4,q$ denote the numbers of these three types of component in the periodic quotient, counting the corner incidences gives
\[
 3c_1+3c_4+2q=2q,
\]
so $c_1=c_4=0$. A finite component has no nonzero translation stabilizer. All its corner incidences must be counted even if the boundary of the period cell cuts through it.

\emph{The combinatorial square grid.} Deleting the internal edges of the components and suppressing P-type vertices gives a planar cell decomposition into convex quadrilaterals. Its vertices are all of type $C$ and have degree four, and the black and white faces alternate around them. Since a C-type vertex is a nonstraight corner of each incident component, no C-type vertex lies in the interior of a coarse edge. Thus adjacent coarse faces meet along full edges, with no T-junctions.

Figure~\ref{fig:coarse-checkerboard} uses the patch for the constant word $2$ in Table~\ref{tab:witnesses}. The marked C-type vertex remains a corner, and the P-type vertex lies inside a coarse edge.

\par\smallskip\noindent\begin{minipage}{\linewidth}\centering
\resizebox{.96\linewidth}{!}{\begingroup
\begin{tikzpicture}[font=\small,>=stealth]
\definecolor{patchink}{HTML}{334751}
\definecolor{patchmark}{HTML}{116B70}
\definecolor{patchp}{HTML}{A64A27}
\definecolor{checkerblack}{HTML}{383B40}
\definecolor{checkerhighlight}{HTML}{61C6C8}

\def\drawphysicalpatch#1{%
  \foreach \i/\xx/\xy in {0/0/0,1/2/0,2/{2+sqrt(3)}/1,3/{4+sqrt(3)}/1}{%
    \foreach \j/\yx/\yy in {0/0/0,1/0/1,2/{-.5}/{1+sqrt(3)/2},3/{-.5}/{2+sqrt(3)/2}}{%
      \coordinate (v-\i-\j) at ({\xx+\yx},{\xy+\yy});
    }
  }
  \foreach \i [evaluate=\i as \ii using int(\i+1)] in {0,1,2}{%
    \foreach \j [evaluate=\j as \jj using int(\j+1)] in {0,1,2}{%
      \pgfmathtruncatemacro{\parity}{mod(\i+\j,2)}
      \path (v-\i-\j) coordinate (a) (v-\ii-\j) coordinate (b)
            (v-\ii-\jj) coordinate (c) (v-\i-\jj) coordinate (d);
      \ifnum\parity=0
        \fill[chainfill] (a)--(b)--(c)--(d)--cycle;
      \else
        \fill[stripfill] (a)--(b)--(c)--(d)--cycle;
      \fi
      \ifnum#1=1
        \coordinate (lo) at ($(a)!.5!(b)$);
        \coordinate (hi) at ($(d)!.5!(c)$);
        \draw[patchink!60,line width=.33pt] (lo)--(hi);
        \ifnum\parity=1
          \ifnum\i=1
            \draw[patchink!60,line width=.33pt] (d)--(lo) (hi)--(b);
          \else
            \draw[patchink!60,line width=.33pt] (a)--(hi) (lo)--(c);
          \fi
        \fi
      \fi
    }
  }
  \foreach \i in {0,...,3}{\draw[patchink,line width=.55pt] (v-\i-0)--(v-\i-1)--(v-\i-2)--(v-\i-3);}
  \foreach \j in {0,...,3}{\draw[patchink,line width=.55pt] (v-0-\j)--(v-1-\j)--(v-2-\j)--(v-3-\j);}
  \draw[patchmark,line width=.9pt] (v-1-1)--(v-2-1)--(v-2-2)--(v-1-2)--cycle;
  \fill[patchmark] (v-1-1) circle[radius=2.1pt]
      node[anchor=north east,inner sep=1pt,xshift=-2pt,yshift=-1pt,fill=white,text=patchmark] {\(\mathrm C\)};
  \ifnum#1=1
    \coordinate (flat-point) at ($(v-1-2)!.5!(v-2-2)$);
    \fill[patchp] (flat-point) circle[radius=2.1pt]
        node[anchor=south east,inner sep=1pt,xshift=-1pt,yshift=1pt,fill=white,text=patchp] {\(\mathrm P\)};
  \else
    \node[text=patchmark,fill=chainfill,inner sep=1pt] at ($(v-1-1)!.5!(v-2-2)$) {\(Q_{11}\)};
  \fi
}

\begin{scope}[scale=.66]
  \drawphysicalpatch{1}
\end{scope}
\begin{scope}[xshift=4.94cm,scale=.66]
  \drawphysicalpatch{0}
\end{scope}
\begin{scope}[shift={(9.86,.03)},scale=.84]
  \foreach \i in {0,1,2}{%
    \foreach \j in {0,1,2}{%
      \pgfmathtruncatemacro{\parity}{mod(\i+\j,2)}
      \ifnum\parity=0
        \fill[checkerblack] (\i,\j) rectangle ++(1,1);
      \else
        \fill[white] (\i,\j) rectangle ++(1,1);
      \fi
    }
  }
  \draw[patchink,line width=.55pt] (0,0) grid (3,3);
  \draw[checkerhighlight,line width=.9pt] (1,1) rectangle (2,2);
  \node[text=white,inner sep=1pt] at (1.5,1.5) {\(Q_{11}\)};
  \filldraw[fill=patchmark,draw=white,line width=.45pt] (1,1) circle[radius=1.9pt]
      node[anchor=north east,inner sep=1pt,xshift=-1pt,yshift=-1pt,fill=white,text=patchmark] {\(\mathrm C\)};
\end{scope}
\draw[->,patchink,line width=.7pt] (3.88,1.29)--(4.47,1.29);
\draw[->,patchink,line width=.7pt] (8.84,1.29)--(9.54,1.29);
\node at (1.74,-.40) {(a) Unit tiles};
\node at (6.67,-.40) {(b) Merged components};
\node at (11.12,-.40) {(c) Auxiliary square grid};
\end{tikzpicture}
\endgroup}

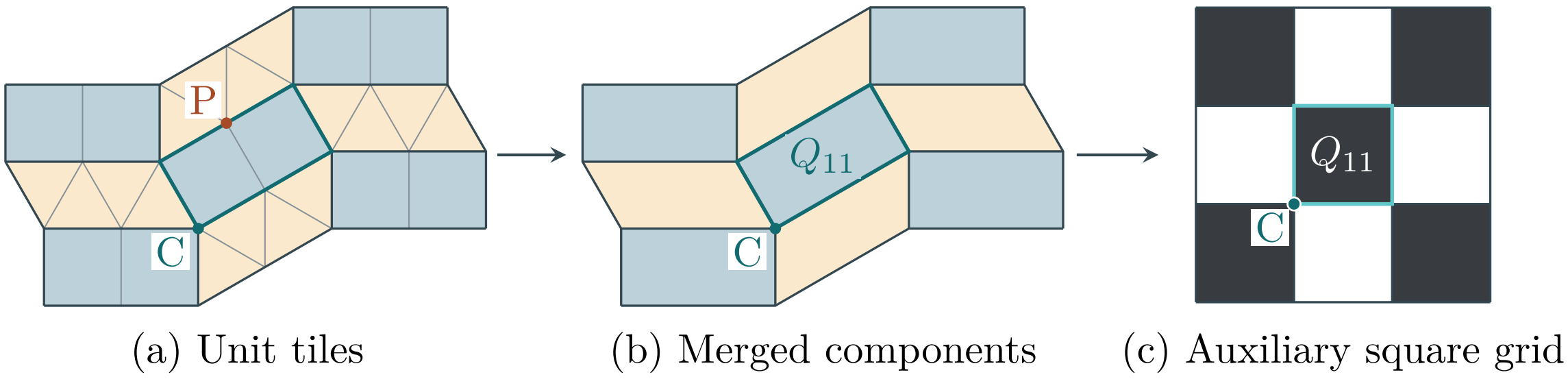
\captionof{figure}{Checkerboard coarsening. Blue chains map to dark gray and orange strips to white in (c).}
\label{fig:coarse-checkerboard}
\end{minipage}\par\smallskip

Giving each coarse face the metric of a unit square makes the periodic quotient a flat torus, since four right angles meet at each vertex. Its Euclidean universal cover develops the coarse faces into the standard square grid.
\end{proof}

Write $Q_{ij}$ for the coarse faces, with $Q_{ij}$ black when $i+j$ is even. The angles of a white face are recorded in southwest, southeast, northeast, and northwest order by $q=(q_0,q_1,q_2,q_3)$, where $+$ denotes $60^\circ$ and $-$ denotes $120^\circ$. There are two signs of each kind on every white face, and the two white angles at any vertex are supplementary. The linear parts of the physical translations acting on the coarse grid lie in $D_4$. The finite-index kernel acts cocompactly by index translations, giving a sublattice of $\mathbb Z^2$ that contains even coordinate-axis periods $2r,2n$. The corresponding Euclidean period vectors may be oblique.

Let $H(i,j)$ and $V(i,j)$ be the lengths of the coarse edges from $(i,j)$ to $(i+1,j)$ and $(i,j+1)$, respectively. In addition to the stated angle conditions, the coarse grid has positive integral edge lengths, unit-width constraints, and period closure. Opposite edges of black faces have equal lengths. On white faces the opposite-edge differences satisfy
\begin{equation}\label{increments}
 H(i,j+1)-H(i,j)=\frac{q_2+q_3}{2},\qquad
 V(i+1,j)-V(i,j)=\frac{q_1+q_2}{2}.
\end{equation}
The alternating sign patterns $+-+-,-+-+$ correspond to parallelograms formed by an even number of triangles. The patterns $++--,--++$ correspond to trapezoids with horizontal bases, with upper minus lower base length equal to $-1,+1$, respectively. The patterns $+--+,-++-$ correspond to trapezoids with vertical bases, with right minus left base length equal to $-1,+1$, respectively. At least one pair of opposite sides of a black rectangle or a white parallelogram has length one. The two legs of a trapezoid formed by an odd number of triangles both have length one. The length increments sum to zero along each coordinate-axis period of the coarse grid.

Summing \eqref{increments} along columns and rows gives a unique minimal assignment of positive integral edge lengths. Every other assignment is obtained by adding nonnegative offsets, constant along each column for horizontal lengths and each row for vertical lengths. Whenever an admissible length assignment exists, the minimal one is also admissible, since decreasing an offset preserves the conditions that a specified edge has length one or that at least one of the relevant edges has length one. Conversely, the admissible periodic coarse faces glue isometrically along matching edges, with two black right angles and two supplementary white angles summing to $2\pi$ at every vertex. Develop the resulting flat torus as in Lemma~\ref{grid} and subdivide the coarse faces into unit tiles. At each coarse vertex the two black faces contribute one square each, and the $60^\circ$ and $120^\circ$ white sectors contribute one and two triangles, respectively. Each subdivision vertex in the interior of a coarse edge meets two squares on one side and three triangles on the other. Since each square chain and triangular strip has all its vertices on its boundary, the resulting tiling is HS.

\begin{figure}[!tbp]
\centering
\begin{minipage}[b]{0.47\linewidth}
\centering
\begin{tikzpicture}[x=1.24cm,y=1.24cm,font=\small]
\pgfmathsetmacro{\triheight}{sqrt(3)/2}
\coordinate (A) at (0,0);
\coordinate (B) at (3,0);
\coordinate (C) at (2.5,\triheight);
\coordinate (D) at (0.5,\triheight);
\fill[stripfill] (A)--(B)--(C)--(D)--cycle;
\draw[orange!45!black,thin]
  (D)--(1,0)--(1.5,\triheight)--(2,0)--(C);
\draw[thick] (A)--(B)--(C)--(D)--cycle;
\node[below left,inner sep=1.5pt] at (A) {$q_0=+$};
\node[below right,inner sep=1.5pt] at (B) {$q_1=+$};
\node[above right,inner sep=1.5pt] at (C) {$q_2=-$};
\node[above left,inner sep=1.5pt] at (D) {$q_3=-$};
\node[below=2.5pt] at (1.5,0) {$3$};
\node[above=2.5pt] at (1.5,\triheight) {$2$};
\node[left=3pt] at (.25,.43) {$1$};
\node[right=3pt] at (2.75,.43) {$1$};
\end{tikzpicture}
\par\small Triangular strip in the tiling
\end{minipage}
\hfill
\begin{minipage}[b]{0.48\linewidth}
\centering
\begin{tikzpicture}[x=1.04cm,y=1.04cm,font=\small]
\foreach \x/\y in {-1/0,0/-1,1/0,0/1}
  \fill[chainfill] (\x,\y) rectangle ++(1,1);
\foreach \x/\y in {-1/0,0/-1,1/0,0/1}
  \draw[gray!65] (\x,\y) rectangle ++(1,1);
\draw[thick] (0,0) rectangle (1,1);
\coordinate (W) at (-.5,.5);
\coordinate (S) at (.5,-.5);
\coordinate (E) at (1.5,.5);
\coordinate (N) at (.5,1.5);
\draw[->,teal!75!black,semithick] (W)--(S) node[pos=.47,below left,inner sep=2pt] {$q_0$};
\draw[->,teal!75!black,semithick] (S)--(E) node[pos=.53,below right,inner sep=2pt] {$q_1$};
\draw[->,teal!75!black,semithick] (E)--(N) node[pos=.47,above right,inner sep=2pt] {$q_2$};
\draw[->,teal!75!black,semithick] (N)--(W) node[pos=.53,above left,inner sep=2pt] {$q_3$};
\foreach \p/\anchor in {W/left,S/below,E/right,N/above}{
  \fill[teal!75!black] (\p) circle (1.1pt);
  \node[\anchor,inner sep=3pt] at (\p) {$\p$};
}
\node at (.5,.5) {$Q_{ij}$};
\end{tikzpicture}
\par\small Auxiliary square grid
\end{minipage}
\caption{White-face angle signs and height differences}
\label{fig:white-face-height}
\end{figure}
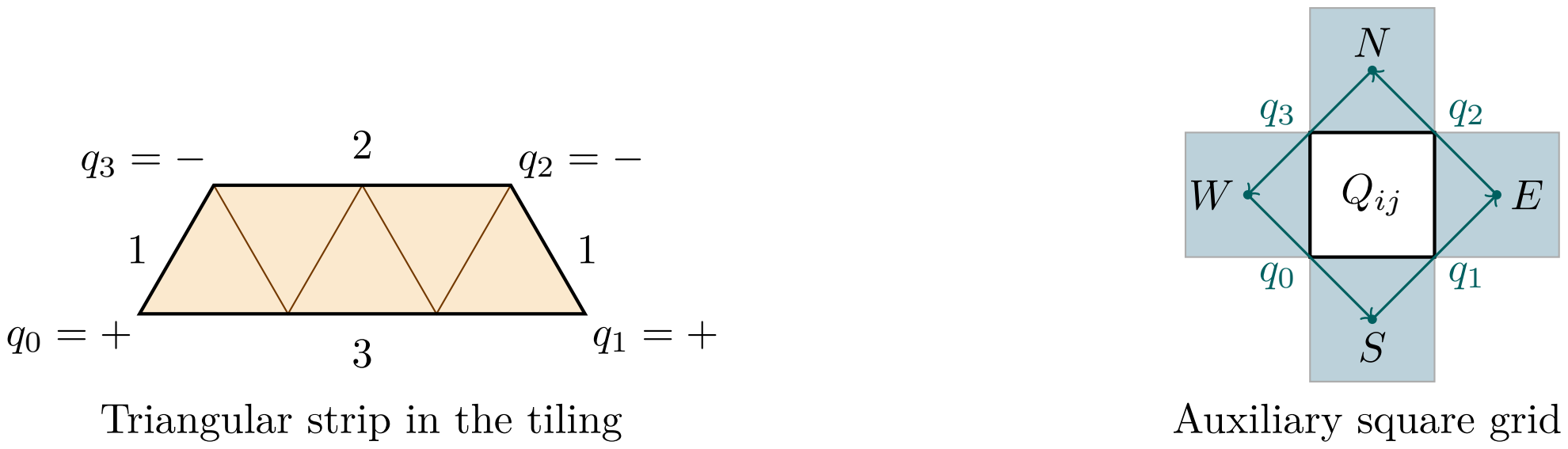

We now record the angle sequences of the white faces by integer heights. In the auxiliary unit-square realization of the coarse grid, joining the centers of the two black faces at each C-type vertex gives a rotated square grid. Denote the black neighbors of a white face in cyclic order by $W,S,E,N$. Define the integer height $h$ by
\begin{equation}\label{heights}
 q=(h_S-h_W,h_E-h_S,h_N-h_E,h_W-h_N).
\end{equation}
Figure~\ref{fig:white-face-height} shows how the angles of a physical white face correspond to height differences on the auxiliary grid.

Supplementarity of the two white angles at each vertex makes the increments agree on shared edges. They sum to zero around each face of the black-face grid and hence integrate on the plane to an integer height, unique up to an additive constant, with adjacent differences $\pm1$. Normalize the heights on the even-even black faces to be even and write
\[
 h(2p,2q)=2w_{pq},\qquad h(2p+1,2q+1)=2z_{pq}+1.
\]
The four neighbors of $z_{pq}$ are $w_{pq},w_{p+1,q},w_{p,q+1},w_{p+1,q+1}$, with
\begin{equation}\label{binaryneighbor}
 w-z\in\{0,1\}\qquad\text{on each adjacent pair}.
\end{equation}

\begin{lemma}\label{winding}
The height fields $w,z$ are periodic with periods $r,n$ in their two index directions. Each field has constant row sums and constant column sums.
\end{lemma}
\begin{proof}
Each coordinate period preserves the angle field, so shifting by that period adds the same constant to both height fields. Denote the two constants by $\alpha,\beta$, respectively. Write $d_H(i,j)=H(i,j+1)-H(i,j)$ and $d_V(i,j)=V(i+1,j)-V(i,j)$. By \eqref{heights}, these increments satisfy
\begin{equation}\label{fourinc}
\begin{array}{ll}
 d_H(2p,2q+1)=z_{p-1,q}-z_{pq},&d_V(2p,2q+1)=w_{p,q+1}-w_{pq},\\
 d_H(2p+1,2q)=w_{pq}-w_{p+1,q},&d_V(2p+1,2q)=z_{pq}-z_{p,q-1}.
\end{array}
\end{equation}
Closure of the actual horizontal edge lengths along each column makes $\sum_qz_{pq}$ independent of $p$. Translating the row index by $r$ adds $n\alpha$ to that sum, hence $\alpha=0$. Closure of the vertical edge lengths likewise gives $r\beta=0$. The four closure conditions then give constant row sums and constant column sums for both fields.
\end{proof}

\section{Height rigidity and sorting periods}\label{sec:rigidity}
\subsection{Rigidity of the two height fields and matrix reduction}\label{sec:coupling}
For any real-valued periodic field $t$ with constant row and column sums, define the normalized prefix quantities
\begin{equation}\label{potential}
\begin{gathered}
 D^t_{pq}=\sum_{j<q}(t_{p-1,j}-t_{pj}),\quad
 R^t_{pq}=\sum_{i<p}(t_{iq}-t_{i,q-1}),\\
 a^t_p=-\min_qD^t_{pq},\quad b^t_q=-\min_pR^t_{pq},\quad
 E^t_{pq}=D^t_{pq}+a^t_p,\quad F^t_{pq}=R^t_{pq}+b^t_q,\\
 A_t=\sum_pa^t_p,\quad B_t=\sum_qb^t_q,
 \quad \mu_t=\frac1{rn}\sum_{p,q}t_{pq},\quad
 \Var(t)=\frac1{rn}\sum_{p,q}(t_{pq}-\mu_t)^2.
\end{gathered}
\end{equation}
The prefix sums start at index zero, and the minima are taken over one full period. Thus $E^t,F^t$ are nonnegative. Write $L=rn$.

\begin{lemma}\label{singleenergy}
For two such fields $u,v$ on a common period cell and any integers $a,b$,
\[
 \sum_{p,q}E^u_{pq}F^v_{p+a,q+b}
 =A_uB_v-\sum_{p,q}\widetilde u_{pq}\widetilde v_{p+a,q+b},
 \qquad \widetilde t=t-\mu_t .
\]
In particular, $\sum E^t_{pq}F^t_{pq}=A_tB_t-L\Var(t)$.
\end{lemma}
\begin{proof}
Centering leaves $D,R$ unchanged. The zero row sums of $\widetilde u$ make $U_{pq}=\sum_{j<q}\widetilde u_{pj}$ periodic, with $D^u_{pq}=U_{p-1,q}-U_{pq}$. Periodic summation by parts in the two indices gives
\[
\begin{aligned}
 \sum_{p,q}D^u_{pq}R^v_{p+a,q+b}
 &=\sum_{p,q}U_{pq}(\widetilde v_{p+a,q+b}-\widetilde v_{p+a,q+b-1})\\
 &=-\sum_{p,q}\widetilde u_{pq}\widetilde v_{p+a,q+b}.
\end{aligned}
\]
Since $\sum_pD^u_{pq}=\sum_qR^v_{pq}=0$, the offsets in \eqref{potential} contribute only $A_uB_v$.
\end{proof}

Summing the increments in \eqref{fourinc} gives the minimal edge lengths
\begin{equation}\label{sixlengths}
\begin{array}{@{}l@{\enspace}l@{}}
H(2p,2q)=H(2p,2q+1)=1+E^z_{pq},&V(2p,2q)=V(2p+1,2q)=1+F^z_{pq},\\
H(2p+1,2q)=1+E^w_{p+1,q},&H(2p+1,2q+1)=1+E^w_{p+1,q+1},\\
V(2p,2q+1)=1+F^w_{p,q+1},&V(2p+1,2q+1)=1+F^w_{p+1,q+1}.
\end{array}
\end{equation}
For the two classes of black faces, the unit-length condition gives $E^zF^z=0$ and $E^wF^w=0$, respectively. The lemma therefore yields
\begin{equation}\label{blackenergy}
 A_zB_z=L\Var(z),\qquad A_wB_w=L\Var(w).
\end{equation}

Write $e_b,e_t,f_l,f_r$ for the four edge lengths of a white face minus one. Its unit-length conditions together are equivalent to
\[
 (e_b+e_t)(f_l+f_r)=0.
\]
For a parallelogram, the product vanishes exactly when at least one pair of opposite sides has length one. For a trapezoid the sum of the excess lengths of the two bases is at least one, since the bases have different integral lengths. The excess lengths of both legs must then vanish. Summing these products over the white faces and substituting \eqref{sixlengths} gives
\begin{equation}\label{coupling}
\begin{split}
\mathcal C={}&\sum_{p,q}(E^z_{pq}+E^z_{p,q+1})
 (F^w_{p,q+1}+F^w_{p+1,q+1})\\
 &+\sum_{p,q}(E^w_{p+1,q}+E^w_{p+1,q+1})
 (F^z_{pq}+F^z_{p+1,q}).
\end{split}
\end{equation}
Since every summand is nonnegative, $\mathcal C=0$ if and only if every white face satisfies its unit-length condition.

For any periodic real-valued fields $w,z$ with constant row and column sums, define $\mathcal C$ by \eqref{coupling}. Choose $(p,q)$ uniformly in their common period cell and $(i,j)$ independently and uniformly in $\{0,1\}^2$. Set $Z=z_{pq}$ and $W=w_{p+i,q+j}$, counting coincident neighbors with multiplicity. Reindexing \eqref{coupling} gives
\[
 \mathcal C=\sum_{p,q}\sum_{i,j\in\{0,1\}}
 \bigl(E^z_{pq}F^w_{p+i,q+j}+E^w_{p+i,q+j}F^z_{pq}\bigr).
\]
Each endpoint is uniform over the sites of its field. Applying Lemma~\ref{singleenergy} to these products, the two centered sums each contribute $-4L\Cov(W,Z)$, so
\begin{equation}\label{mixedenergy}
 \frac{\mathcal C}{4}=A_zB_w+A_wB_z-2L\Cov(W,Z).
\end{equation}

\begin{theorem}[Rigidity of real-valued height fields]\label{realrigidity}
Let $w,z$ be periodic real-valued fields on a common $r\times n$ period cell, each with constant row sums and constant column sums. Suppose that they satisfy the black-face conditions $E^wF^w=E^zF^z=0$ entrywise and the white-face condition $\mathcal C=0$. Then at least one of $w,z$ is constant.

For a periodic HS tiling with a C-type vertex, one can choose the parity classes of the black faces and the additive constant of $h$ so that
\[
 h(2p,2q)=0,\qquad h(2p+1,2q+1)=\eta_{pq}\in\{\pm1\},
\]
where the binary matrix $x=\frac{1+\eta}{2}$ has constant row sums and constant column sums.
\end{theorem}
\begin{proof}
Put $a=A_z,b=B_z,c=A_w,d=B_w$, all of which are nonnegative. The single-field energy identity gives $ab=L\Var(Z)$ and $cd=L\Var(W)$. By \eqref{mixedenergy} and $\mathcal C=0$,
\[
 ad+bc=2L\Cov(W,Z)
 \le 2L\sqrt{\Var(W)\Var(Z)}
 =2\sqrt{abcd}\le ad+bc.
\]
Equality holds throughout. If both variances are positive, equality in Cauchy--Schwarz for the distribution on adjacent pairs yields a single $\lambda>0$ such that
\[
 \widetilde w_{p+i,q+j}=\lambda\,\widetilde z_{pq}
 \qquad\text{for every }(p,q)\text{ and }i,j\in\{0,1\}.
\]
In the periodic lift to the plane, the four $w$-neighbors of each $z$-site have the same value. Every edge of the $w$-grid joins two neighbors of a common $z$-site, so $w$ is constant, contradicting its positive variance.

For the HS tiling, the minimal metric satisfies the black- and white-face conditions, and Lemma~\ref{winding} gives periodicity and constant row and column sums. If $z$ is the constant field, shifting the origin by $(1,1)$ and subtracting one from all heights gives $w'_{pq}=z_{pq}$ and $z'_{pq}=w_{p+1,q+1}-1$. Thus we may assume $w\equiv k$. By \eqref{binaryneighbor}, $z\in\{k-1,k\}$, so subtracting $2k$ from the heights gives the stated normalization and $x=z-k+1$.
\end{proof}

The white-face coupling condition is essential. Modulo five, take $w_{pq}=1_{q=p+2}$ and $z_{pq}=-1_{q=p}$. Both fields have constant row sums and constant column sums, and each black-face energy vanishes. All four neighbors in $w$ of a nonzero entry of $z$ vanish, so the adjacency differences are $0$ or $1$ and $\Cov(W,Z)=\frac1{25}$. Substituting $(A_w,B_w,A_z,B_z)=(1,4,4,1)$ in \eqref{mixedenergy} yields $\frac{\mathcal C}{4}=15$, violating the white-face unit-length condition.

\subsection{Sorting periods and centering translations}\label{sec:sorting}
The matrix reduction gives the white-face angle signs in cyclic order as
\begin{equation}\label{matrixangle}
\begin{split}
 q_{2p,2q+1}&=(-\eta_{p-1,q},\eta_{pq},-\eta_{pq},\eta_{p-1,q}),\\
 q_{2p+1,2q}&=(\eta_{p,q-1},-\eta_{p,q-1},\eta_{pq},-\eta_{pq}).
\end{split}
\end{equation}
Consider a periodic binary matrix $x$ on an $r\times n$ cell with constant row and column sums. If each column contains $d$ entries equal to one, the common row sum is $\frac{dn}{r}$. We call $x$ \emph{nondegenerate} if $0<d<r$. Applying \eqref{potential} to $x$, we write $e=E^x$, $f=F^x$, $A=A_x$, and $B=B_x$.

In the normalization of Theorem~\ref{realrigidity}, $w\equiv0$ and $z=x-1$. The potentials in \eqref{potential} depend only on differences, so $E^z=e$, $F^z=f$, and $E^w=F^w=0$. Define the energy by
\[
 \Phi(x)=\sum ef=AB-\frac{dn(r-d)}r.
\]
We call $x$ \emph{admissible} if $\Phi(x)=0$.

\begin{lemma}\label{metricunique}
A nondegenerate matrix is realized by an HS tiling if and only if it is admissible. In that case $A,B>0$, and the minimal metric is the unique admissible assignment of positive integer lengths to the coarse edges. Every odd--odd black face is a unit square, and at least one even--even black face is a non-unit rectangle.
\end{lemma}
\begin{proof}
By \eqref{sixlengths}, the odd--odd black faces in the minimal metric are unit squares. Each white face shares two opposite edges with them, so its unit-width condition holds. On the even--even black faces the condition is $ef=0$ entrywise, equivalent to $\Phi(x)=0$ since $e,f\ge0$. The minimal-metric construction in Section~\ref{sec:preliminaries} now gives the equivalence.

For an admissible matrix, $AB=\frac{dn(r-d)}{r}>0$. Any admissible metric adds nonnegative offsets $\alpha_i$ to the horizontal lengths in column $i$ and $\beta_j$ to the vertical lengths in row $j$. Since $\sum_q f_{pq}=B>0$, every $p$ has some $q$ with $f_{pq}>0$. This even--even black face already has vertical length greater than one, so its horizontal length must remain one and $\alpha_{2p}=0$. Likewise, $\sum_p e_{pq}=A>0$ forces $\beta_{2q}=0$ and gives an even--even black face of horizontal length greater than one.

Each row of $x$ contains both zero and one. At a sign change between consecutive columns, \eqref{matrixangle} gives a trapezoid with vertical bases and unit horizontal legs, forcing $\alpha_{2p+1}=0$. A sign change in each column similarly forces $\beta_{2q+1}=0$. Thus all offsets vanish.
\end{proof}

\begin{lemma}[Sorting period formula]\label{sorting}
Every nondegenerate admissible matrix has the translation period
\[
 x_{p+d,q+A}=x_{pq}.
\]
If the matrix has density one half and its least pure row and column periods are $r_0,n_0$, then both periods are even and
\begin{equation}\label{centering}
 x_{p+\frac{r_0}{2},\,q+\frac{n_0}{2}}=x_{pq}.
\end{equation}
\end{lemma}
\begin{proof}
\emph{The local update.} Use the column index $q$ as time. The state $(u,h)=(\eta_{\cdot,q-1},e_{\cdot,q})$ records the preceding sign column and the current gaps $h_p=H(2p,2q)-1$. Thus $u$ has $d$ positive signs and $h\in\mathbb Z_{\ge0}^r$ satisfies $\sum h=A$. Write
\[
 \delta(u)_p=\frac{u_{p-1}-u_p}{2}.
\]
If the next column is $v=\eta_{\cdot,q}$, then
\[
 f_{p+1,q}-f_{pq}=\frac{v_p-u_p}{2},\qquad h_pf_{pq}=0,
 \qquad h'_p=h_p+\delta(v)_p.
\]
Call the indices with $h_p>0$ anchors. At each anchor $f_{pq}=0$, so the numbers of positive signs in $u$ and $v$ between successive anchors agree. At indices in the interior of a segment, $h_p=0$ and $h'_p\ge0$ imply $v_{p-1}\ge v_p$. Thus $v$ is obtained uniquely by sorting each segment with positive signs first and negative signs last. Denote the update by $T(u,h)=(v,h+\delta(v))$.
This rule is defined for every state satisfying the conditions on $r,d,A$ above. At a zero gap, sorting gives $\delta(v)_p\ge0$. At a positive integer gap, $h_p+\delta(v)_p\ge1-1=0$. All gaps therefore remain nonnegative.

\emph{The core.} Define
\[
 \mathcal K=\{(u,h):h-\delta(u)\ge0\}.
\]
Since $h'-\delta(v)=h\ge0$, every updated state lies in $\mathcal K$, and hence so does every periodic state. Within $\mathcal K$, a zero gap gives $u_{p-1}\le u_p$, so the input order in each cluster of coincident positions places negative signs first.

\emph{Discrete transport on a circle.} Choose an ordered lift to the integers with
\[
 X_p-X_{p-1}=h_p,\qquad X_{p+r}=X_p+A.
\]
View these coordinates modulo $A$ as signed points on $\mathbb Z/A\mathbb Z$, allowing multiplicity at each position. At each step, first sort each cluster in its output order to obtain $v$. The positive points then stay fixed, and the negative points advance by one
\[
 X'_p=X_p+\frac{1-v_p}{2}.
\]
It follows that $X'_p-X'_{p-1}=h_p+\delta(v)_p$, exactly the gap update under $T$.

This step preserves the weak order of the positions. Distinct initial positions are at least one unit apart, and each point moves by either zero or one. At a shared position the sorting puts the stationary positive points before the moving negative points. At a shared destination, the negative points arrive from the preceding position and precede the positive points that remained there. This restores the input order required in the core. The argument includes arbitrary multiplicities and the case $A=1$.

Let $P_j,N_j$ be the multiplicities of the two signs at the integer position $j$. Disregarding the order labels, the position update is
\[
 P'_j=P_j,\qquad N'_j=N_{j-1}\qquad(j\bmod A).
\]
After $A$ steps, the multiset of signed positions is restored. The two bi-infinite ordered lifts therefore differ by a common integer shift $s$ of the labels around the circle
\[
 X_p(A)=X_{p+s}(0),\qquad u_p(A)=u_{p+s}(0).
\]
Coincident points of the same sign are counted in their order within each cluster.

Exactly $r-d$ negative points advance at each step, so the total displacement in $A$ steps is $A(r-d)$. On the other hand, summing with $X_{p+r}=X_p+A$ gives
\[
 \sum_{p=0}^{r-1}(X_{p+s}-X_p)=sA.
\]
Thus $s=r-d$. Let $S$ denote the cyclic shift $(Sy)_p=y_{p+1}$, acting on states by $S(u,h)=(Su,Sh)$. Then
\begin{equation}\label{discreteperiod}
 T^A=S^{r-d}=S^{-d}\quad\text{on }\mathcal K.
\end{equation}
For $m=\frac{r}{\gcd(r,d)}$, \eqref{discreteperiod} gives $T^{Am}=S^{-dm}=\mathrm{id}$ on $\mathcal K$, since $S^r=\mathrm{id}$. Thus $T$ is bijective there. Applied to the matrix columns, \eqref{discreteperiod} gives $x_{p+d,q+A}=x_{pq}$.

\emph{Centering in the least pure periods.} At density one half, the row and column sums in the $r_0\times n_0$ cell show that both periods are even. Let $A_0$ be the canonical total horizontal excess in this cell. The period formula gives $\bigl(\frac{r_0}{2},A_0\bigr)$. Doubling this vector and subtracting $(r_0,0)$ gives the pure period $(0,2A_0)$, so $n_0\mid2A_0$. If $n_0\mid A_0$, subtracting $(0,A_0)$ would give a smaller pure row period $\bigl(\frac{r_0}{2},0\bigr)$. Thus $A_0\equiv\frac{n_0}{2}\pmod{n_0}$, which gives \eqref{centering}.
\end{proof}
The centering translation will be used in Section~\ref{sec:exclusion} to classify the groups with reflections. The discrete transport representation draws on the free-trajectory method for equal-mass hard-point particles~\cite{gas}.

\begin{theorem}\label{inverse}
For integers $r,d,A$ with $0<d<r$ and $A\ge1$, put $g=\gcd(r,d)$ and $Q=\frac{Ar}{g}$. Let $\mathcal M_{r,d,A}$ be the set of admissible binary $r\times Q$ matrices with labeled rows and columns, column sum $d$, and canonical total horizontal excess $A$.

Every core state has period dividing $Q$, and there is an explicit bijection between $\mathcal K$ and $\mathcal M_{r,d,A}$. Their common cardinality is
\[
 \frac rA\binom{A+d-1}{d}\binom{A+r-d-1}{r-d}.
\]
Every such matrix has canonical total vertical excess $B=\frac{d(r-d)}{g}$.
\end{theorem}
\begin{proof}
Given $(u^0,h^0)\in\mathcal K$, write
$T^q(u^0,h^0)=(u^q,h^q)$. Equation \eqref{discreteperiod} gives $T^Q=\mathrm{id}$, so we may set
\[
 x_{pq}=\frac{1+u^{q+1}_p}{2},\qquad q\in\mathbb Z/Q\mathbb Z.
\]
Each column contains exactly $d$ ones. The gap update becomes
\begin{equation}\label{inversegap}
 h^{q+1}_p-h^q_p=x_{p-1,q}-x_{pq}.
\end{equation}
Summing over the period in $q$ telescopes on the left and shows that the row sums agree. Their common value is $\frac{Qd}{r}=\frac{Ad}{g}$.

For each step, construct a nonnegative flow $f_{pq}$. Lift the anchor indices periodically to $\mathbb Z$. For consecutive lifted anchors $i<j$, set $f_{iq}=0$ and define the flow on $[i,j)$ by
\begin{equation}\label{inverseflux}
 f_{p+1,q}-f_{pq}=x_{pq}-x_{p,q-1}.
\end{equation}
Sorting puts all positive signs first, so each prefix of the output has at least as many positive signs as the corresponding prefix of the input. Hence $f_{pq}\ge0$. The total number of positive signs in the segment stays the same, so $f_{jq}=0$, as required at the next anchor. In particular,
\[
 h^q_pf_{pq}=0,\qquad \min_p f_{pq}=0.
\]
The second equality holds because $\sum_p h^q_p=A>0$ gives an anchor at every step. Equation \eqref{inverseflux} and this normalization uniquely determine $f$, which is therefore the canonical potential $F^x$ of the matrix.

To see that each row of $h$ attains zero, let $J_p=\sum_q f_{pq}$. Summing \eqref{inverseflux} over time gives $J_{p+1}=J_p$. If some $h^q_p$ were positive for every $q$, the complementarity condition would force $f$ to vanish on that row, so $J_p=0$. Since $J$ is constant and $f\ge0$, all entries of $f$ would vanish. Equation \eqref{inverseflux} would then make $x$ independent of $q$. Summing \eqref{inversegap} over time would make it independent of $p$ as well, contradicting $0<d<r$. Thus
\[
 \min_q h^q_p=0\quad\text{for every }p.
\]
Equation \eqref{inversegap} and this normalization uniquely give $h^q_p=E^x_{pq}$. The canonical total horizontal excess is therefore $A$, and $E^xF^x=0$, so $\Phi(x)=0$.

Conversely, for any $x\in\mathcal M_{r,d,A}$, take
\[
 (u^0,h^0)=(2x_{\cdot,Q-1}-1,E^x_{\cdot,0}).
\]
The gap recurrence gives $h^0-\delta(u^0)=E^x_{\cdot,Q-1}\ge0$, so this state belongs to the core. Lemma~\ref{sorting} recovers the matrix column by column, proving bijectivity. The energy identity $AB=\frac{Qd(r-d)}{r}$ now gives $B=\frac{d(r-d)}{g}$.

For the count, distribute $d$ positive and $r-d$ negative signs among $A$ sites by stars and bars, giving the two binomial factors. Order the signs at each site with negatives first. Mark one of the $r$ occurrences, recording its rank among ties. Translation modulo $A$ acts freely on marked configurations. Putting the marked occurrence at $X_0=0$ identifies the orbits with core states and gives the factor $\frac rA$.
\end{proof}

This parametrization covers every periodic nondegenerate admissible matrix. Keep the chosen row period $r$ and the canonical total horizontal excess $A$. By \eqref{discreteperiod}, the least temporal period of the state divides $Q$. Repeating the least column period to reach $Q$ gives an element of $\mathcal M_{r,d,A}$. This repetition leaves the canonical horizontal potential and $A$ unchanged. To construct a tiling, one may choose a core state, iterate the sorting rule, and develop the coarse faces with their prescribed metric.

Theorem~\ref{inverse} counts \emph{labeled matrices} on the specified period cell, which may be nonprimitive, and distinct matrices can represent isometric tilings.

\section{Classification of the full wallpaper groups}\label{sec:classification}
\subsection{Symmetry criterion and excluded groups}\label{sec:exclusion}
Every symmetry preserves the maximal square and triangular components. The induced action on the coarse grid is faithful because three noncollinear vertices determine an isometry. Since $\mathbb Z^2\rtimes D_4$ has no element of order three, this action recovers the five exclusions of Berry et al.~\cite{berry}.

\begin{proposition}[Matrix criterion for the full symmetry group]\label{groupcriterion}
Let $x$ be a nondegenerate admissible matrix and put $\eta=2x-1$. Let $M\in D_4$ be a signed permutation matrix and let $a,b\in\mathbb Z$. The action on coarse \emph{face indices}
\[
 g_f(i,j)=M(i,j)+2(a,b)
\]
is induced by an isometry of the tiling if and only if, for every $p,q$,
\begin{equation}\label{signedaction}
 \eta_{\,M(p,q)+(a,b)+\frac{M\boldsymbol1-\boldsymbol1}{2}}
       =\det(M)\eta_{pq},\qquad \boldsymbol1=(1,1).
\end{equation}
These actions account for all geometric symmetries.
\end{proposition}
\begin{proof}
The odd--odd black faces are unit squares, whereas the even--even class includes a non-unit rectangle. A symmetry therefore cannot interchange these classes. It preserves the black and white classes, so the translation part of the action on coarse face indices has both coordinates even. This gives the stated form. Applying the action to $(2p+1,2q+1)$, then dividing by two and subtracting $\frac{(1,1)}{2}$, gives the index on the left of \eqref{signedaction}.

Around a white face, the angle signs are successive directed differences of the neighboring black-face heights. An orientation-preserving action leaves this cyclic order intact, while an orientation-reversing action reverses it. Thus the pulled-back height is $\det(M)$ times the original height plus a global constant. The normalization to zero on the even--even black faces forces this constant to vanish. This proves necessity.

Conversely, \eqref{signedaction} preserves the cyclic angle data at every white face and the right angles at the black faces. The pullback metric is admissible for the same angle field and therefore equals the original metric by Lemma~\ref{metricunique}. The boundary determines the unit subdivision of every single-width square strip or triangular strip. The isometries of the coarse faces thus agree on shared edges and give a global isometry of the developed plane preserving all subdivisions. The canonical duality transfers it to a symmetry of the pentagonal tiling.
\end{proof}

Table~\ref{tab:matrix-actions} makes \eqref{signedaction} explicit, with $s$ given by $\eta_{p',q'}=s\eta_{pq}$. The map $R$ is a quarter-turn in the coarse coordinates, and $s_x,s_y$ reverse the first and second coordinates, respectively.

\noindent\begin{minipage}{\linewidth}
\centering\small
\captionof{table}{Induced actions on matrix indices and conditions for a reflection}\label{tab:matrix-actions}
\begin{tabularx}{\linewidth}{@{}YYYY@{}}\toprule
$M$&$(p',q')$&$s$&Condition for a reflection\\\midrule
$I$&$(p+a,q+b)$&$+1$&---\\
$R$&$(a-q-1,b+p)$&$+1$&---\\
$R^2$&$(a-p-1,b-q-1)$&$+1$&---\\
$R^3$&$(a+q,b-p-1)$&$+1$&---\\
$s_x$&$(a-p-1,b+q)$&$-1$&$b=0$\\
$s_y$&$(a+p,b-q-1)$&$-1$&$a=0$\\
$s_d$&$(a+q,b+p)$&$-1$&$a+b=0$\\
$s_{-d}$&$(a-q-1,b-p-1)$&$-1$&$a=b$\\\bottomrule
\end{tabularx}
\end{minipage}
\par\smallskip

An orientation-reversing lift to the infinite grid induces a reflection precisely when $g_f^2=\mathrm{id}$, equivalently $(I+M)(a,b)=0$. Thus an offset class modulo the chosen period lattice admits a reflection precisely when one of its representatives satisfies this condition.

A nonzero coarse translation cannot be a Euclidean rotation, since its vertex orbits are infinite while a bounded circle contains only finitely many vertices. Actions with $M=R,R^2,R^3$ have finite order. Hence $M=I$ characterizes the full translation subgroup.

For a nondegenerate admissible matrix, an orientation-reversing symmetry permutes the indices of the square period torus of side $\operatorname{lcm}(r,n)$ and negates $\eta$ by \eqref{signedaction}. Thus $\eta$ has mean $\frac{2d}{r}-1=0$, so the matrix has density $\frac12$. If $r_0,n_0$ are its least pure row and column periods, Lemma~\ref{sorting} gives the centering period $\bigl(\frac{r_0}{2},\frac{n_0}{2}\bigr)$.

Neither diagonal can be a reflection direction. For a reflection with linear part $s_d$, we have $b=-a$, so each index on the integer line $p-q=a$ is fixed. The sign condition would give $\eta=-\eta$ there. With linear part $s_{-d}$, a reflection requires $a=b$ and gives the same contradiction on the integer line $p+q=a-1$.

Suppose now that the tiling admits a reflection. After interchanging the coarse coordinates if necessary, its linear part on face indices is $s_x$. Let $U,V$ be the Euclidean translation vectors corresponding to the least pure periods. The linear part of the reflection negates $U$ and fixes $V$, so $U\perp V$. The centering period gives the Euclidean translation by $\frac{U+V}{2}$.

Conjugating a matrix translation $(a,b)$ by the reflection gives $(-a,b)$, so $(2a,0)$ and $(0,2b)$ are pure periods. Modulo the least pure periods, the only possible nonzero residue is $\bigl(\frac{r_0}{2},\frac{n_0}{2}\bigr)$, since either half-period alone would contradict minimality. Thus the rectangle with sides $U,V$ is centered. Its side translations generate an index-two sublattice of the full translation lattice, which has basis $\frac{U+V}{2},\frac{V-U}{2}$.

Suppose a symmetry $g$ acts on face indices by $g_f(i,j)=s_y(i,j)+2(a,b)$. Its square gives the pure matrix period $(2a,0)$, so $2a=mr_0$ for some $m\in\mathbb Z$. Let $\tau$ be the centering translation with matrix period $(\frac{r_0}{2},\frac{n_0}{2})$. The first offset parameter of $\tau^{-m}g$ is $a-\frac{mr_0}{2}=0$. Thus the coset with linear part $s_y$, when present, contains a reflection with axis parallel to $U$. The resulting wallpaper group is $cm$ if the point group is generated by a single reflection and $cmm$ if the point group is $D_2$.

With point group $D_4$, a quarter-turn interchanges the least pure periods up to sign, so $|U|=|V|$. The full translation lattice basis above then gives a primitive square cell with diagonal directions parallel to $U,V$. The mirrors lie in these directions, since diagonal reflections in the coarse coordinates have been excluded. This gives $p4g$ and completes the exclusion of $pm,pmg,pmm,p4m$.

\begin{figure}[!htbp]\centering
\resizebox{.83\linewidth}{!}{\begin{tikzpicture}[font=\small,line cap=round,line join=round,>=stealth]
  \begin{scope}[x=1.35cm,y=.49cm]
    \node[above=3pt] at (1,4) {Periods in matrix coordinates};
    \draw[black!45] (0,0) rectangle (2,4);
    \draw[->,semithick] (0,0) -- (2,0)
      node[midway,below=4pt] {$(2,0)$};
    \draw[->,semithick] (0,0) -- (0,4)
      node[midway,left=3pt] {$(0,4)$};
    \draw[->,teal!65!black,semithick,shorten >=1.5pt] (0,0) -- (1,2);
    \fill[teal!65!black] (1,2) circle (1.65pt)
      node[anchor=south,inner sep=2.5pt] {$\tau=(1,2)$};
    \foreach \pt in {(0,0),(2,0),(0,4),(2,4)}
      \fill \pt circle (1.35pt);
  \end{scope}
  \begin{scope}[xshift=4.7cm,yshift=.93cm,x=1.4cm,y=.67cm]
    \node[anchor=west] at (-.45,1.99) {$g(p,q)=(p+1,1-q)$};
    \draw[blue!62!black,dashed] (-.48,.5) -- (1.27,.5)
      node[right,black,inner sep=3pt] {glide axis $q=\tfrac12$};
    \draw[teal!65!black,semithick] (-.48,-.5) -- (1.27,-.5)
      node[right,black,inner sep=3pt] {mirror axis $q=-\tfrac12$};
    \coordinate (A) at (0,0);
    \coordinate (B) at (1,1);
    \coordinate (C) at (0,-1);
    \draw[->,blue!62!black,semithick,shorten >=2pt] (A) -- (B);
    \draw[->,teal!65!black,semithick,shorten >=2pt] (B) -- (C)
      node[pos=.44,right=2pt,inner sep=1pt] {$-\tau$};
    \fill (A) circle (1.55pt) node[left=2pt] {$A$};
    \fill (B) circle (1.55pt) node[above right,inner sep=1pt] {$gA$};
    \fill (C) circle (1.55pt) node[right=2pt] {$\tau^{-1}gA$};
    \node[anchor=west] at (-.45,-1.92)
      {$(\tau^{-1}g)(p,q)=(p,-1-q)$};
  \end{scope}
\end{tikzpicture}}
\caption{Cancellation of the axial glide offset by centering}
\label{fig:centered-reflection}
\end{figure}
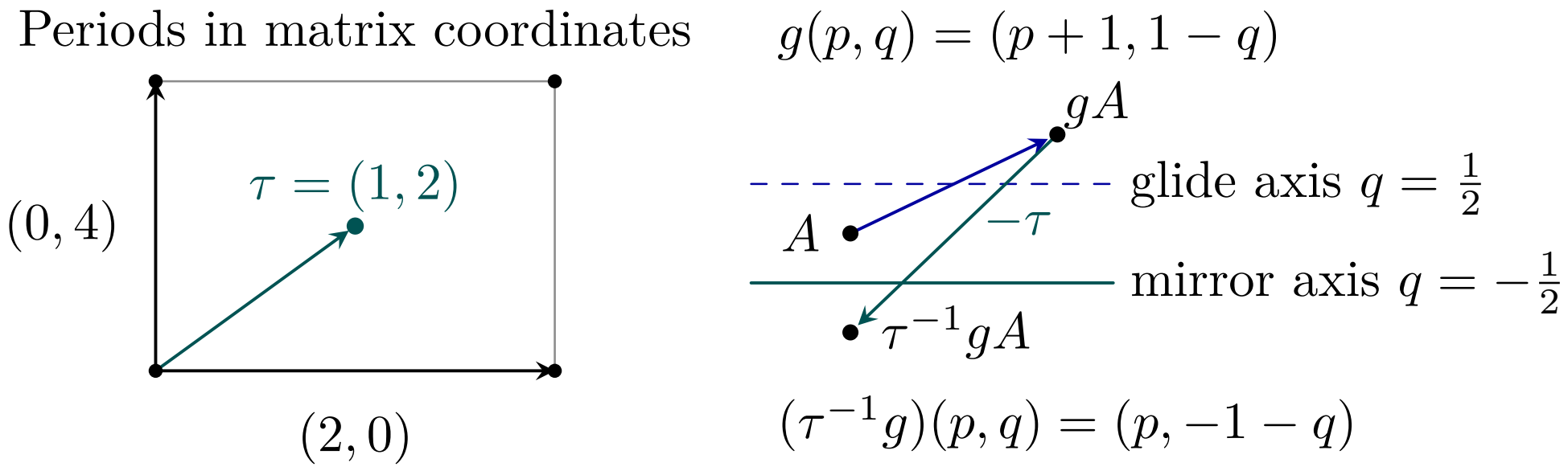

Figure~\ref{fig:centered-reflection} shows the composition $\tau^{-1}g$ in matrix coordinates for the $cmm$ construction of Table~\ref{tab:witnesses}.

It remains to treat the case of two constant height fields. Every white face is then a parallelogram and all increments vanish, so $H(i,j)=a_i$ and $V(i,j)=b_j$. The black and white faces require $(a_i-1)(b_j-1)=0$, so all edge lengths in at least one direction are one. Interchanging the axes if necessary, set $V=1$. Normalize the angle field by taking
\begin{equation}\label{word}
 H(i,j)=a_i,\quad V(i,j)=1,\quad q_{ij,k}=(-1)^{i+1+k}.
\end{equation}
Along each coarse row, runs of squares alternate with runs of triangle pairs, with lengths $a_i$. The next coarse row exchanges the two types at every index $i$. Thus $(a_i)$ gives the cyclic run lengths of Roth's binary necklace for HS strip tilings~\cite{roth}.

In a mixed tiling, some $a_i>1$, so interchanging the coarse axes does not preserve lengths. For this case, use coarse \emph{vertex} coordinates $g_v(i,j)=M(i,j)+(u,v)$ to distinguish the offsets from the face-index offsets above. Substitution in \eqref{word} gives the necessary and sufficient conditions in Table~\ref{tab:word-actions}.

\noindent\begin{minipage}{\linewidth}
\centering\small
\captionof{table}{Actions on coarse vertices and word conditions}\label{tab:word-actions}
\begin{tabularx}{\linewidth}{@{}YYY@{}}\toprule
Action on vertices&Parity of the offsets&Condition on the word\\\midrule
$(i+u,j+v)$&$u,v$ both even&$a_{i+u}=a_i$\\
$(-i+u,-j+v)$&$u,v$ both odd&$a_i=a_{u-1-i}$\\
$(-i+u,j+v)$&$u$ even, $v$ odd&$a_i=a_{u-1-i}$\\
$(i+u,-j+v)$&$u$ odd, $v$ even&$a_{i+u}=a_i$\\\bottomrule
\end{tabularx}
\end{minipage}
\par\smallskip

The squares of the last two actions are the grid translations $(0,2v)$ and $(2u,0)$, respectively. The parity conditions on the integer offsets $v$ and $u$ make these translations nonzero, so both actions induce glide reflections. This gives $p1$, $p2$, $pg$, and $pgg$, the four groups reported by Roth~\cite{roth} for mixed HS strip tilings.

Excluding the nine groups above leaves the eight groups in Theorem~\ref{main}.

\Needspace{5\baselineskip}
\subsection{Constructions and verification for the eight groups}\label{sec:witnesses}
The four words give admissible lengths in \eqref{word}. The four matrices have constant row and column sums and pairs $(A,B)=(2,2),(1,1),(2,1),(3,3)$ in the order of Table~\ref{tab:witnesses}. Their energies $\Phi$ vanish by the formula in Section~\ref{sec:sorting}. The reconstruction in Section~\ref{sec:preliminaries} and inverse duality then give the eight pentagonal tilings.

Appendix~\ref{app:verification} gives the checks of word periods and reversals, the matrix symmetry checks using Proposition~\ref{groupcriterion}, and the derivation of the primitive-cell counts in Table~\ref{tab:witnesses}. An independent geometric check over $\mathbb Q(\sqrt3)$ verifies the reconstructed square--triangle tilings and determines their full symmetry groups, including their translation lattices and mirror directions.

\begin{figure}[!htbp]
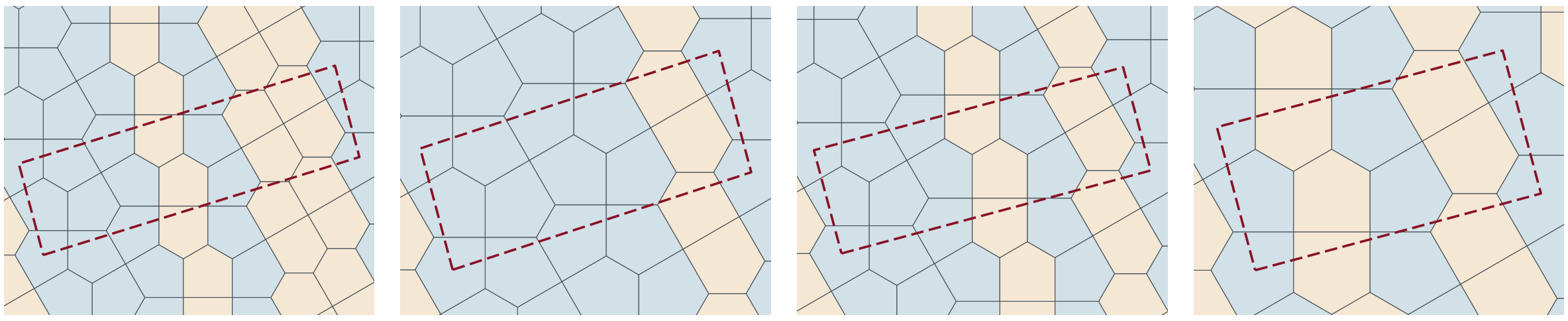
\centering
\begin{tabular}{@{}c@{\hspace{2mm}}c@{\hspace{2mm}}c@{\hspace{2mm}}c@{}}
\resizebox{.235\linewidth}{!}{\input{figures/p1.tex}}&
\resizebox{.235\linewidth}{!}{\begin{tikzpicture}[x=1cm,y=1cm,line join=round]
\clip (0,0) rectangle (7.2,6);
\path[draw=tileedge,line width=.42pt,fill=tilefillP] (-0.3146807,-0.6214649) -- (0.7796155,0.0103273) -- (0.2813367,0.8733715) -- (-0.4481941,0.8733715) -- (-0.8129594,0.2415793) -- cycle;
\path[draw=tileedge,line width=.42pt,fill=tilefillP] (-0.3146807,-0.6214649) -- (0.1835981,-1.4845091) -- (0.9131289,-1.4845091) -- (1.2778943,-0.8527169) -- (0.7796155,0.0103273) -- cycle;
\path[draw=tileedge,line width=.42pt,fill=tilefillP] (-0.9464728,1.7364156) -- (0.1478233,2.3682078) -- (-0.3504555,3.2312520) -- (-1.0799862,3.2312520) -- (-1.4447516,2.5994598) -- cycle;
\path[draw=tileedge,line width=.42pt,fill=tilefillP] (-0.9464728,1.7364156) -- (-0.4481941,0.8733715) -- (0.2813367,0.8733715) -- (0.6461021,1.5051636) -- (0.1478233,2.3682078) -- cycle;
\path[draw=tileedge,line width=.42pt,fill=tilefillP] (-1.5782650,4.0942962) -- (-1.0799862,3.2312520) -- (-0.3504555,3.2312520) -- (0.0143099,3.8630442) -- (-0.4839689,4.7260883) -- cycle;
\path[draw=tileedge,line width=.42pt,fill=tilefillP] (6.1271687,-1.0839689) -- (7.2214649,-0.4521767) -- (6.7231861,0.4108675) -- (5.9936553,0.4108675) -- (5.6288899,-0.2209247) -- cycle;
\path[draw=tileedge,line width=.42pt,fill=tilefillC] (1.6426597,0.5086061) -- (2.2744519,0.1438407) -- (3.1374960,0.6421195) -- (2.6392172,1.5051636) -- (1.6426597,1.5051636) -- cycle;
\path[draw=tileedge,line width=.42pt,fill=tilefillC] (2.2744519,-0.8527169) -- (3.2710094,-0.8527169) -- (3.6357748,-0.2209247) -- (3.1374960,0.6421195) -- (2.2744519,0.1438407) -- cycle;
\path[draw=tileedge,line width=.42pt,fill=tilefillC] (0.7796155,0.0103273) -- (1.2778943,-0.8527169) -- (2.2744519,-0.8527169) -- (2.2744519,0.1438407) -- (1.6426597,0.5086061) -- cycle;
\path[draw=tileedge,line width=.42pt,fill=tilefillC] (3.1374960,0.6421195) -- (4.0005402,1.1403983) -- (4.0005402,2.1369558) -- (3.0039826,2.1369558) -- (2.6392172,1.5051636) -- cycle;
\path[draw=tileedge,line width=.42pt,fill=tilefillC] (3.1374960,0.6421195) -- (3.6357748,-0.2209247) -- (4.6323324,-0.2209247) -- (4.6323324,0.7756329) -- (4.0005402,1.1403983) -- cycle;
\path[draw=tileedge,line width=.42pt,fill=tilefillC] (4.0005402,1.1403983) -- (4.6323324,0.7756329) -- (5.4953765,1.2739117) -- (4.9970978,2.1369558) -- (4.0005402,2.1369558) -- cycle;
\path[draw=tileedge,line width=.42pt,fill=tilefillC] (4.6323324,-0.2209247) -- (5.6288899,-0.2209247) -- (5.9936553,0.4108675) -- (5.4953765,1.2739117) -- (4.6323324,0.7756329) -- cycle;
\path[draw=tileedge,line width=.42pt,fill=tilefillP] (5.4953765,1.2739117) -- (6.5896727,1.9057038) -- (6.0913939,2.7687480) -- (5.3618631,2.7687480) -- (4.9970978,2.1369558) -- cycle;
\path[draw=tileedge,line width=.42pt,fill=tilefillP] (5.4953765,1.2739117) -- (5.9936553,0.4108675) -- (6.7231861,0.4108675) -- (7.0879515,1.0426597) -- (6.5896727,1.9057038) -- cycle;
\path[draw=tileedge,line width=.42pt,fill=tilefillC] (0.7796155,0.0103273) -- (1.6426597,0.5086061) -- (1.6426597,1.5051636) -- (0.6461021,1.5051636) -- (0.2813367,0.8733715) -- cycle;
\path[draw=tileedge,line width=.42pt,fill=tilefillC] (1.0108675,2.8664866) -- (1.6426597,2.5017212) -- (2.5057038,3.0000000) -- (2.0074251,3.8630442) -- (1.0108675,3.8630442) -- cycle;
\path[draw=tileedge,line width=.42pt,fill=tilefillC] (1.6426597,1.5051636) -- (2.6392172,1.5051636) -- (3.0039826,2.1369558) -- (2.5057038,3.0000000) -- (1.6426597,2.5017212) -- cycle;
\path[draw=tileedge,line width=.42pt,fill=tilefillC] (0.1478233,2.3682078) -- (0.6461021,1.5051636) -- (1.6426597,1.5051636) -- (1.6426597,2.5017212) -- (1.0108675,2.8664866) -- cycle;
\path[draw=tileedge,line width=.42pt,fill=tilefillC] (2.5057038,3.0000000) -- (3.3687480,3.4982788) -- (3.3687480,4.4948364) -- (2.3721904,4.4948364) -- (2.0074251,3.8630442) -- cycle;
\path[draw=tileedge,line width=.42pt,fill=tilefillC] (2.5057038,3.0000000) -- (3.0039826,2.1369558) -- (4.0005402,2.1369558) -- (4.0005402,3.1335134) -- (3.3687480,3.4982788) -- cycle;
\path[draw=tileedge,line width=.42pt,fill=tilefillC] (3.3687480,3.4982788) -- (4.0005402,3.1335134) -- (4.8635844,3.6317922) -- (4.3653056,4.4948364) -- (3.3687480,4.4948364) -- cycle;
\path[draw=tileedge,line width=.42pt,fill=tilefillC] (4.0005402,2.1369558) -- (4.9970978,2.1369558) -- (5.3618631,2.7687480) -- (4.8635844,3.6317922) -- (4.0005402,3.1335134) -- cycle;
\path[draw=tileedge,line width=.42pt,fill=tilefillP] (4.8635844,3.6317922) -- (5.9578805,4.2635844) -- (5.4596017,5.1266285) -- (4.7300710,5.1266285) -- (4.3653056,4.4948364) -- cycle;
\path[draw=tileedge,line width=.42pt,fill=tilefillP] (4.8635844,3.6317922) -- (5.3618631,2.7687480) -- (6.0913939,2.7687480) -- (6.4561593,3.4005402) -- (5.9578805,4.2635844) -- cycle;
\path[draw=tileedge,line width=.42pt,fill=tilefillC] (0.1478233,2.3682078) -- (1.0108675,2.8664866) -- (1.0108675,3.8630442) -- (0.0143099,3.8630442) -- (-0.3504555,3.2312520) -- cycle;
\path[draw=tileedge,line width=.42pt,fill=tilefillC] (0.3790753,5.2243671) -- (1.0108675,4.8596017) -- (1.8739117,5.3578805) -- (1.3756329,6.2209247) -- (0.3790753,6.2209247) -- cycle;
\path[draw=tileedge,line width=.42pt,fill=tilefillC] (1.0108675,3.8630442) -- (2.0074251,3.8630442) -- (2.3721904,4.4948364) -- (1.8739117,5.3578805) -- (1.0108675,4.8596017) -- cycle;
\path[draw=tileedge,line width=.42pt,fill=tilefillC] (-0.4839689,4.7260883) -- (0.0143099,3.8630442) -- (1.0108675,3.8630442) -- (1.0108675,4.8596017) -- (0.3790753,5.2243671) -- cycle;
\path[draw=tileedge,line width=.42pt,fill=tilefillC] (1.8739117,5.3578805) -- (2.7369558,5.8561593) -- (2.7369558,6.8527169) -- (1.7403983,6.8527169) -- (1.3756329,6.2209247) -- cycle;
\path[draw=tileedge,line width=.42pt,fill=tilefillC] (1.8739117,5.3578805) -- (2.3721904,4.4948364) -- (3.3687480,4.4948364) -- (3.3687480,5.4913939) -- (2.7369558,5.8561593) -- cycle;
\path[draw=tileedge,line width=.42pt,fill=tilefillC] (2.7369558,5.8561593) -- (3.3687480,5.4913939) -- (4.2317922,5.9896727) -- (3.7335134,6.8527169) -- (2.7369558,6.8527169) -- cycle;
\path[draw=tileedge,line width=.42pt,fill=tilefillC] (3.3687480,4.4948364) -- (4.3653056,4.4948364) -- (4.7300710,5.1266285) -- (4.2317922,5.9896727) -- (3.3687480,5.4913939) -- cycle;
\path[draw=tileedge,line width=.42pt,fill=tilefillP] (4.2317922,5.9896727) -- (5.3260883,6.6214649) -- (4.8278096,7.4845091) -- (4.0982788,7.4845091) -- (3.7335134,6.8527169) -- cycle;
\path[draw=tileedge,line width=.42pt,fill=tilefillP] (4.2317922,5.9896727) -- (4.7300710,5.1266285) -- (5.4596017,5.1266285) -- (5.8243671,5.7584207) -- (5.3260883,6.6214649) -- cycle;
\path[draw=tileedge,line width=.42pt,fill=tilefillC] (-0.4839689,4.7260883) -- (0.3790753,5.2243671) -- (0.3790753,6.2209247) -- (-0.6174823,6.2209247) -- (-0.9822476,5.5891325) -- cycle;
\path[draw=tileedge,line width=.42pt,fill=tilefillC] (7.2214649,-0.4521767) -- (8.0845091,0.0461021) -- (8.0845091,1.0426597) -- (7.0879515,1.0426597) -- (6.7231861,0.4108675) -- cycle;
\path[draw=tileedge,line width=.42pt,fill=tilefillC] (6.5896727,1.9057038) -- (7.0879515,1.0426597) -- (8.0845091,1.0426597) -- (8.0845091,2.0392172) -- (7.4527169,2.4039826) -- cycle;
\path[draw=tileedge,line width=.42pt,fill=tilefillC] (6.5896727,1.9057038) -- (7.4527169,2.4039826) -- (7.4527169,3.4005402) -- (6.4561593,3.4005402) -- (6.0913939,2.7687480) -- cycle;
\path[draw=tileedge,line width=.42pt,fill=tilefillC] (6.8209247,4.7618631) -- (7.4527169,4.3970978) -- (8.3157610,4.8953765) -- (7.8174823,5.7584207) -- (6.8209247,5.7584207) -- cycle;
\path[draw=tileedge,line width=.42pt,fill=tilefillC] (5.9578805,4.2635844) -- (6.4561593,3.4005402) -- (7.4527169,3.4005402) -- (7.4527169,4.3970978) -- (6.8209247,4.7618631) -- cycle;
\path[draw=tileedge,line width=.42pt,fill=tilefillC] (5.9578805,4.2635844) -- (6.8209247,4.7618631) -- (6.8209247,5.7584207) -- (5.8243671,5.7584207) -- (5.4596017,5.1266285) -- cycle;
\path[draw=tileedge,line width=.42pt,fill=tilefillC] (6.8209247,5.7584207) -- (7.8174823,5.7584207) -- (8.1822476,6.3902129) -- (7.6839689,7.2532571) -- (6.8209247,6.7549783) -- cycle;
\path[draw=tileedge,line width=.42pt,fill=tilefillC] (5.3260883,6.6214649) -- (5.8243671,5.7584207) -- (6.8209247,5.7584207) -- (6.8209247,6.7549783) -- (6.1891325,7.1197437) -- cycle;
\draw[input period cell] (1.0108675,0.8733715) -- (6.8209247,2.7687480) -- (6.1891325,5.1266285) -- (0.3790753,3.2312520) -- cycle;
\end{tikzpicture}
}&
\resizebox{.235\linewidth}{!}{\input{figures/pg.tex}}&
\resizebox{.235\linewidth}{!}{\begin{tikzpicture}[x=1cm,y=1cm,line join=round]
\clip (0,0) rectangle (7.2,6);
\path[draw=tileedge,line width=.42pt,fill=tilefillP] (-0.3710794,-0.8980101) -- (0.9193423,-0.1529848) -- (0.3317594,0.8647386) -- (-0.5285217,0.8647386) -- (-0.9586623,0.1197133) -- cycle;
\path[draw=tileedge,line width=.42pt,fill=tilefillP] (-1.1161046,1.8824621) -- (0.1743170,2.6274874) -- (-0.4132659,3.6452108) -- (-1.2735470,3.6452108) -- (-1.7036876,2.9001855) -- cycle;
\path[draw=tileedge,line width=.42pt,fill=tilefillP] (-1.1161046,1.8824621) -- (-0.5285217,0.8647386) -- (0.3317594,0.8647386) -- (0.7618999,1.6097639) -- (0.1743170,2.6274874) -- cycle;
\path[draw=tileedge,line width=.42pt,fill=tilefillP] (-1.8611299,4.6629343) -- (-1.2735470,3.6452108) -- (-0.4132659,3.6452108) -- (0.0168746,4.3902361) -- (-0.5707083,5.4079596) -- cycle;
\path[draw=tileedge,line width=.42pt,fill=tilefillP] (1.9370657,0.4345981) -- (2.6820910,0.0044575) -- (3.4271163,0.4345981) -- (3.4271163,1.6097639) -- (1.9370657,1.6097639) -- cycle;
\path[draw=tileedge,line width=.42pt,fill=tilefillP] (2.6820910,-1.1707083) -- (4.1721416,-1.1707083) -- (4.1721416,0.0044575) -- (3.4271163,0.4345981) -- (2.6820910,0.0044575) -- cycle;
\path[draw=tileedge,line width=.42pt,fill=tilefillC] (0.9193423,-0.1529848) -- (1.5069252,-1.1707083) -- (2.6820910,-1.1707083) -- (2.6820910,0.0044575) -- (1.9370657,0.4345981) -- cycle;
\path[draw=tileedge,line width=.42pt,fill=tilefillC] (3.4271163,0.4345981) -- (4.1721416,0.0044575) -- (5.1898650,0.5920404) -- (4.6022821,1.6097639) -- (3.4271163,1.6097639) -- cycle;
\path[draw=tileedge,line width=.42pt,fill=tilefillC] (4.1721416,-1.1707083) -- (5.3473074,-1.1707083) -- (5.7774479,-0.4256830) -- (5.1898650,0.5920404) -- (4.1721416,0.0044575) -- cycle;
\path[draw=tileedge,line width=.42pt,fill=tilefillP] (5.1898650,0.5920404) -- (6.4802867,1.3370657) -- (5.8927037,2.3547892) -- (5.0324227,2.3547892) -- (4.6022821,1.6097639) -- cycle;
\path[draw=tileedge,line width=.42pt,fill=tilefillP] (5.1898650,0.5920404) -- (5.7774479,-0.4256830) -- (6.6377290,-0.4256830) -- (7.0678696,0.3193423) -- (6.4802867,1.3370657) -- cycle;
\path[draw=tileedge,line width=.42pt,fill=tilefillC] (0.9193423,-0.1529848) -- (1.9370657,0.4345981) -- (1.9370657,1.6097639) -- (0.7618999,1.6097639) -- (0.3317594,0.8647386) -- cycle;
\path[draw=tileedge,line width=.42pt,fill=tilefillP] (1.1920404,3.2150703) -- (1.9370657,2.7849297) -- (2.6820910,3.2150703) -- (2.6820910,4.3902361) -- (1.1920404,4.3902361) -- cycle;
\path[draw=tileedge,line width=.42pt,fill=tilefillP] (1.9370657,1.6097639) -- (3.4271163,1.6097639) -- (3.4271163,2.7849297) -- (2.6820910,3.2150703) -- (1.9370657,2.7849297) -- cycle;
\path[draw=tileedge,line width=.42pt,fill=tilefillC] (0.1743170,2.6274874) -- (0.7618999,1.6097639) -- (1.9370657,1.6097639) -- (1.9370657,2.7849297) -- (1.1920404,3.2150703) -- cycle;
\path[draw=tileedge,line width=.42pt,fill=tilefillC] (2.6820910,3.2150703) -- (3.4271163,2.7849297) -- (4.4448397,3.3725126) -- (3.8572568,4.3902361) -- (2.6820910,4.3902361) -- cycle;
\path[draw=tileedge,line width=.42pt,fill=tilefillC] (3.4271163,1.6097639) -- (4.6022821,1.6097639) -- (5.0324227,2.3547892) -- (4.4448397,3.3725126) -- (3.4271163,2.7849297) -- cycle;
\path[draw=tileedge,line width=.42pt,fill=tilefillP] (4.4448397,3.3725126) -- (5.7352614,4.1175379) -- (5.1476785,5.1352614) -- (4.2873974,5.1352614) -- (3.8572568,4.3902361) -- cycle;
\path[draw=tileedge,line width=.42pt,fill=tilefillP] (4.4448397,3.3725126) -- (5.0324227,2.3547892) -- (5.8927037,2.3547892) -- (6.3228443,3.0998145) -- (5.7352614,4.1175379) -- cycle;
\path[draw=tileedge,line width=.42pt,fill=tilefillC] (0.1743170,2.6274874) -- (1.1920404,3.2150703) -- (1.1920404,4.3902361) -- (0.0168746,4.3902361) -- (-0.4132659,3.6452108) -- cycle;
\path[draw=tileedge,line width=.42pt,fill=tilefillP] (0.4470152,5.9955425) -- (1.1920404,5.5654019) -- (1.9370657,5.9955425) -- (1.9370657,7.1707083) -- (0.4470152,7.1707083) -- cycle;
\path[draw=tileedge,line width=.42pt,fill=tilefillP] (1.1920404,4.3902361) -- (2.6820910,4.3902361) -- (2.6820910,5.5654019) -- (1.9370657,5.9955425) -- (1.1920404,5.5654019) -- cycle;
\path[draw=tileedge,line width=.42pt,fill=tilefillC] (-0.5707083,5.4079596) -- (0.0168746,4.3902361) -- (1.1920404,4.3902361) -- (1.1920404,5.5654019) -- (0.4470152,5.9955425) -- cycle;
\path[draw=tileedge,line width=.42pt,fill=tilefillC] (1.9370657,5.9955425) -- (2.6820910,5.5654019) -- (3.6998145,6.1529848) -- (3.1122315,7.1707083) -- (1.9370657,7.1707083) -- cycle;
\path[draw=tileedge,line width=.42pt,fill=tilefillC] (2.6820910,4.3902361) -- (3.8572568,4.3902361) -- (4.2873974,5.1352614) -- (3.6998145,6.1529848) -- (2.6820910,5.5654019) -- cycle;
\path[draw=tileedge,line width=.42pt,fill=tilefillP] (3.6998145,6.1529848) -- (4.2873974,5.1352614) -- (5.1476785,5.1352614) -- (5.5778190,5.8802867) -- (4.9902361,6.8980101) -- cycle;
\path[draw=tileedge,line width=.42pt,fill=tilefillC] (-0.5707083,5.4079596) -- (0.4470152,5.9955425) -- (0.4470152,7.1707083) -- (-0.7281507,7.1707083) -- (-1.1582912,6.4256830) -- cycle;
\path[draw=tileedge,line width=.42pt,fill=tilefillC] (7.2253119,-1.4434065) -- (8.2430354,-0.8558236) -- (8.2430354,0.3193423) -- (7.0678696,0.3193423) -- (6.6377290,-0.4256830) -- cycle;
\path[draw=tileedge,line width=.42pt,fill=tilefillC] (6.4802867,1.3370657) -- (7.0678696,0.3193423) -- (8.2430354,0.3193423) -- (8.2430354,1.4945081) -- (7.4980101,1.9246486) -- cycle;
\path[draw=tileedge,line width=.42pt,fill=tilefillC] (6.4802867,1.3370657) -- (7.4980101,1.9246486) -- (7.4980101,3.0998145) -- (6.3228443,3.0998145) -- (5.8927037,2.3547892) -- cycle;
\path[draw=tileedge,line width=.42pt,fill=tilefillP] (6.7529848,4.7051208) -- (7.4980101,4.2749803) -- (8.2430354,4.7051208) -- (8.2430354,5.8802867) -- (6.7529848,5.8802867) -- cycle;
\path[draw=tileedge,line width=.42pt,fill=tilefillC] (5.7352614,4.1175379) -- (6.3228443,3.0998145) -- (7.4980101,3.0998145) -- (7.4980101,4.2749803) -- (6.7529848,4.7051208) -- cycle;
\path[draw=tileedge,line width=.42pt,fill=tilefillC] (5.7352614,4.1175379) -- (6.7529848,4.7051208) -- (6.7529848,5.8802867) -- (5.5778190,5.8802867) -- (5.1476785,5.1352614) -- cycle;
\path[draw=tileedge,line width=.42pt,fill=tilefillP] (6.7529848,5.8802867) -- (8.2430354,5.8802867) -- (8.2430354,7.0554525) -- (7.4980101,7.4855930) -- (6.7529848,7.0554525) -- cycle;
\path[draw=tileedge,line width=.42pt,fill=tilefillC] (4.9902361,6.8980101) -- (5.5778190,5.8802867) -- (6.7529848,5.8802867) -- (6.7529848,7.0554525) -- (6.0079596,7.4855930) -- cycle;
\draw[input period cell] (1.1920404,0.8647386) -- (6.7529848,2.3547892) -- (6.0079596,5.1352614) -- (0.4470152,3.6452108) -- cycle;
\end{tikzpicture}
}\\
$p1\;(1123)$&$p2\;(1112)$&$pg\;(1122)$&$pgg\;(2)$
\end{tabular}
\caption{Pentagonal tilings from periodic words}\label{fig:words}
\end{figure}

\begin{figure}[!htbp]
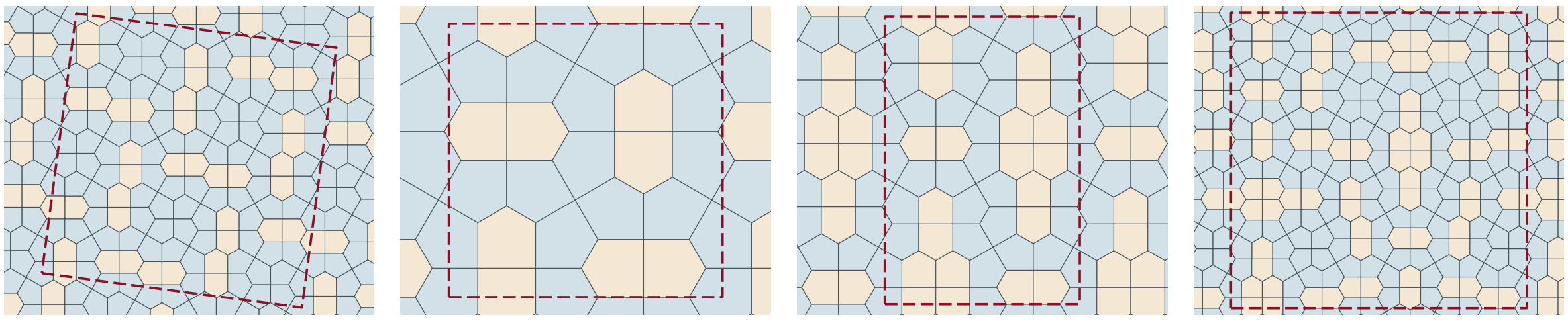
\centering
\begin{tabular}{@{}c@{\hspace{2mm}}c@{\hspace{2mm}}c@{\hspace{2mm}}c@{}}
\resizebox{.235\linewidth}{!}{\input{figures/p4.tex}}&
\resizebox{.235\linewidth}{!}{\begin{tikzpicture}[x=1cm,y=1cm,line join=round]
\clip (0,0) rectangle (7.2,6);
\path[draw=tileedge,line width=.42pt,fill=tilefillC] (-0.5995670,-0.5498918) -- (-0.0369317,-0.8747294) -- (0.7316424,-0.4309929) -- (0.2879059,0.3375812) -- (-0.5995670,0.3375812) -- cycle;
\path[draw=tileedge,line width=.42pt,fill=tilefillC] (-0.5995670,4.7749459) -- (-0.0369317,4.4501082) -- (0.7316424,4.8938447) -- (0.2879059,5.6624188) -- (-0.5995670,5.6624188) -- cycle;
\path[draw=tileedge,line width=.42pt,fill=tilefillP] (-0.5995670,0.3375812) -- (0.2879059,0.3375812) -- (0.6127435,0.9002165) -- (0.2879059,1.4628518) -- (-0.5995670,1.4628518) -- cycle;
\path[draw=tileedge,line width=.42pt,fill=tilefillC] (-0.5995670,1.4628518) -- (0.2879059,1.4628518) -- (0.7316424,2.2314259) -- (-0.0369317,2.6751624) -- (-0.5995670,2.3503247) -- cycle;
\path[draw=tileedge,line width=.42pt,fill=tilefillC] (-0.0369317,2.6751624) -- (0.7316424,2.2314259) -- (1.1753788,3.0000000) -- (0.8505412,3.5626353) -- (-0.0369317,3.5626353) -- cycle;
\path[draw=tileedge,line width=.42pt,fill=tilefillC] (-0.0369317,3.5626353) -- (0.8505412,3.5626353) -- (1.1753788,4.1252706) -- (0.7316424,4.8938447) -- (-0.0369317,4.4501082) -- cycle;
\path[draw=tileedge,line width=.42pt,fill=tilefillP] (-0.5995670,5.6624188) -- (0.2879059,5.6624188) -- (0.6127435,6.2250541) -- (0.2879059,6.7876894) -- (-0.5995670,6.7876894) -- cycle;
\path[draw=tileedge,line width=.42pt,fill=tilefillC] (2.0628518,-1.1995670) -- (2.9503247,-1.1995670) -- (3.3940612,-0.4309929) -- (2.6254871,0.0127435) -- (2.0628518,-0.3120941) -- cycle;
\path[draw=tileedge,line width=.42pt,fill=tilefillC] (0.7316424,-0.4309929) -- (1.1753788,-1.1995670) -- (2.0628518,-1.1995670) -- (2.0628518,-0.3120941) -- (1.5002165,0.0127435) -- cycle;
\path[draw=tileedge,line width=.42pt,fill=tilefillC] (4.1626353,-0.8747294) -- (4.7252706,-0.5498918) -- (4.7252706,0.3375812) -- (3.8377977,0.3375812) -- (3.3940612,-0.4309929) -- cycle;
\path[draw=tileedge,line width=.42pt,fill=tilefillC] (4.7252706,-0.5498918) -- (5.2879059,-0.8747294) -- (6.0564800,-0.4309929) -- (5.6127435,0.3375812) -- (4.7252706,0.3375812) -- cycle;
\path[draw=tileedge,line width=.42pt,fill=tilefillC] (0.7316424,-0.4309929) -- (1.5002165,0.0127435) -- (1.5002165,0.9002165) -- (0.6127435,0.9002165) -- (0.2879059,0.3375812) -- cycle;
\path[draw=tileedge,line width=.42pt,fill=tilefillP] (1.5002165,0.0127435) -- (2.0628518,-0.3120941) -- (2.6254871,0.0127435) -- (2.6254871,0.9002165) -- (1.5002165,0.9002165) -- cycle;
\path[draw=tileedge,line width=.42pt,fill=tilefillP] (1.5002165,0.9002165) -- (2.6254871,0.9002165) -- (2.6254871,1.7876894) -- (2.0628518,2.1125271) -- (1.5002165,1.7876894) -- cycle;
\path[draw=tileedge,line width=.42pt,fill=tilefillC] (0.6127435,0.9002165) -- (1.5002165,0.9002165) -- (1.5002165,1.7876894) -- (0.7316424,2.2314259) -- (0.2879059,1.4628518) -- cycle;
\path[draw=tileedge,line width=.42pt,fill=tilefillC] (2.6254871,0.0127435) -- (3.3940612,-0.4309929) -- (3.8377977,0.3375812) -- (3.5129600,0.9002165) -- (2.6254871,0.9002165) -- cycle;
\path[draw=tileedge,line width=.42pt,fill=tilefillC] (2.6254871,0.9002165) -- (3.5129600,0.9002165) -- (3.8377977,1.4628518) -- (3.3940612,2.2314259) -- (2.6254871,1.7876894) -- cycle;
\path[draw=tileedge,line width=.42pt,fill=tilefillC] (1.5002165,1.7876894) -- (2.0628518,2.1125271) -- (2.0628518,3.0000000) -- (1.1753788,3.0000000) -- (0.7316424,2.2314259) -- cycle;
\path[draw=tileedge,line width=.42pt,fill=tilefillC] (2.0628518,2.1125271) -- (2.6254871,1.7876894) -- (3.3940612,2.2314259) -- (2.9503247,3.0000000) -- (2.0628518,3.0000000) -- cycle;
\path[draw=tileedge,line width=.42pt,fill=tilefillP] (2.0628518,3.0000000) -- (2.9503247,3.0000000) -- (3.2751624,3.5626353) -- (2.9503247,4.1252706) -- (2.0628518,4.1252706) -- cycle;
\path[draw=tileedge,line width=.42pt,fill=tilefillP] (1.1753788,3.0000000) -- (2.0628518,3.0000000) -- (2.0628518,4.1252706) -- (1.1753788,4.1252706) -- (0.8505412,3.5626353) -- cycle;
\path[draw=tileedge,line width=.42pt,fill=tilefillC] (2.0628518,4.1252706) -- (2.9503247,4.1252706) -- (3.3940612,4.8938447) -- (2.6254871,5.3375812) -- (2.0628518,5.0127435) -- cycle;
\path[draw=tileedge,line width=.42pt,fill=tilefillC] (0.7316424,4.8938447) -- (1.1753788,4.1252706) -- (2.0628518,4.1252706) -- (2.0628518,5.0127435) -- (1.5002165,5.3375812) -- cycle;
\path[draw=tileedge,line width=.42pt,fill=tilefillP] (3.8377977,0.3375812) -- (4.7252706,0.3375812) -- (4.7252706,1.4628518) -- (3.8377977,1.4628518) -- (3.5129600,0.9002165) -- cycle;
\path[draw=tileedge,line width=.42pt,fill=tilefillC] (3.3940612,2.2314259) -- (3.8377977,1.4628518) -- (4.7252706,1.4628518) -- (4.7252706,2.3503247) -- (4.1626353,2.6751624) -- cycle;
\path[draw=tileedge,line width=.42pt,fill=tilefillC] (4.1626353,4.4501082) -- (4.7252706,4.7749459) -- (4.7252706,5.6624188) -- (3.8377977,5.6624188) -- (3.3940612,4.8938447) -- cycle;
\path[draw=tileedge,line width=.42pt,fill=tilefillC] (3.3940612,2.2314259) -- (4.1626353,2.6751624) -- (4.1626353,3.5626353) -- (3.2751624,3.5626353) -- (2.9503247,3.0000000) -- cycle;
\path[draw=tileedge,line width=.42pt,fill=tilefillC] (3.2751624,3.5626353) -- (4.1626353,3.5626353) -- (4.1626353,4.4501082) -- (3.3940612,4.8938447) -- (2.9503247,4.1252706) -- cycle;
\path[draw=tileedge,line width=.42pt,fill=tilefillC] (4.7252706,4.7749459) -- (5.2879059,4.4501082) -- (6.0564800,4.8938447) -- (5.6127435,5.6624188) -- (4.7252706,5.6624188) -- cycle;
\path[draw=tileedge,line width=.42pt,fill=tilefillP] (4.7252706,0.3375812) -- (5.6127435,0.3375812) -- (5.9375812,0.9002165) -- (5.6127435,1.4628518) -- (4.7252706,1.4628518) -- cycle;
\path[draw=tileedge,line width=.42pt,fill=tilefillC] (4.7252706,1.4628518) -- (5.6127435,1.4628518) -- (6.0564800,2.2314259) -- (5.2879059,2.6751624) -- (4.7252706,2.3503247) -- cycle;
\path[draw=tileedge,line width=.42pt,fill=tilefillP] (4.1626353,2.6751624) -- (4.7252706,2.3503247) -- (5.2879059,2.6751624) -- (5.2879059,3.5626353) -- (4.1626353,3.5626353) -- cycle;
\path[draw=tileedge,line width=.42pt,fill=tilefillC] (5.2879059,2.6751624) -- (6.0564800,2.2314259) -- (6.5002165,3.0000000) -- (6.1753788,3.5626353) -- (5.2879059,3.5626353) -- cycle;
\path[draw=tileedge,line width=.42pt,fill=tilefillP] (4.1626353,3.5626353) -- (5.2879059,3.5626353) -- (5.2879059,4.4501082) -- (4.7252706,4.7749459) -- (4.1626353,4.4501082) -- cycle;
\path[draw=tileedge,line width=.42pt,fill=tilefillC] (5.2879059,3.5626353) -- (6.1753788,3.5626353) -- (6.5002165,4.1252706) -- (6.0564800,4.8938447) -- (5.2879059,4.4501082) -- cycle;
\path[draw=tileedge,line width=.42pt,fill=tilefillC] (0.7316424,4.8938447) -- (1.5002165,5.3375812) -- (1.5002165,6.2250541) -- (0.6127435,6.2250541) -- (0.2879059,5.6624188) -- cycle;
\path[draw=tileedge,line width=.42pt,fill=tilefillP] (1.5002165,5.3375812) -- (2.0628518,5.0127435) -- (2.6254871,5.3375812) -- (2.6254871,6.2250541) -- (1.5002165,6.2250541) -- cycle;
\path[draw=tileedge,line width=.42pt,fill=tilefillC] (2.6254871,5.3375812) -- (3.3940612,4.8938447) -- (3.8377977,5.6624188) -- (3.5129600,6.2250541) -- (2.6254871,6.2250541) -- cycle;
\path[draw=tileedge,line width=.42pt,fill=tilefillP] (3.8377977,5.6624188) -- (4.7252706,5.6624188) -- (4.7252706,6.7876894) -- (3.8377977,6.7876894) -- (3.5129600,6.2250541) -- cycle;
\path[draw=tileedge,line width=.42pt,fill=tilefillP] (4.7252706,5.6624188) -- (5.6127435,5.6624188) -- (5.9375812,6.2250541) -- (5.6127435,6.7876894) -- (4.7252706,6.7876894) -- cycle;
\path[draw=tileedge,line width=.42pt,fill=tilefillC] (6.0564800,-0.4309929) -- (6.5002165,-1.1995670) -- (7.3876894,-1.1995670) -- (7.3876894,-0.3120941) -- (6.8250541,0.0127435) -- cycle;
\path[draw=tileedge,line width=.42pt,fill=tilefillC] (6.0564800,-0.4309929) -- (6.8250541,0.0127435) -- (6.8250541,0.9002165) -- (5.9375812,0.9002165) -- (5.6127435,0.3375812) -- cycle;
\path[draw=tileedge,line width=.42pt,fill=tilefillP] (6.8250541,0.0127435) -- (7.3876894,-0.3120941) -- (7.9503247,0.0127435) -- (7.9503247,0.9002165) -- (6.8250541,0.9002165) -- cycle;
\path[draw=tileedge,line width=.42pt,fill=tilefillP] (6.8250541,0.9002165) -- (7.9503247,0.9002165) -- (7.9503247,1.7876894) -- (7.3876894,2.1125271) -- (6.8250541,1.7876894) -- cycle;
\path[draw=tileedge,line width=.42pt,fill=tilefillC] (5.9375812,0.9002165) -- (6.8250541,0.9002165) -- (6.8250541,1.7876894) -- (6.0564800,2.2314259) -- (5.6127435,1.4628518) -- cycle;
\path[draw=tileedge,line width=.42pt,fill=tilefillC] (6.8250541,1.7876894) -- (7.3876894,2.1125271) -- (7.3876894,3.0000000) -- (6.5002165,3.0000000) -- (6.0564800,2.2314259) -- cycle;
\path[draw=tileedge,line width=.42pt,fill=tilefillP] (6.5002165,3.0000000) -- (7.3876894,3.0000000) -- (7.3876894,4.1252706) -- (6.5002165,4.1252706) -- (6.1753788,3.5626353) -- cycle;
\path[draw=tileedge,line width=.42pt,fill=tilefillC] (6.0564800,4.8938447) -- (6.5002165,4.1252706) -- (7.3876894,4.1252706) -- (7.3876894,5.0127435) -- (6.8250541,5.3375812) -- cycle;
\path[draw=tileedge,line width=.42pt,fill=tilefillC] (6.0564800,4.8938447) -- (6.8250541,5.3375812) -- (6.8250541,6.2250541) -- (5.9375812,6.2250541) -- (5.6127435,5.6624188) -- cycle;
\path[draw=tileedge,line width=.42pt,fill=tilefillP] (6.8250541,5.3375812) -- (7.3876894,5.0127435) -- (7.9503247,5.3375812) -- (7.9503247,6.2250541) -- (6.8250541,6.2250541) -- cycle;
\draw[input period cell] (0.9375812,0.3375812) -- (6.2624188,0.3375812) -- (6.2624188,5.6624188) -- (0.9375812,5.6624188) -- cycle;
\end{tikzpicture}
}&
\resizebox{.235\linewidth}{!}{\input{figures/cmm.tex}}&
\resizebox{.235\linewidth}{!}{\input{figures/cm.tex}}\\
$p4$&$p4g$&$cmm$&$cm$
\end{tabular}
\caption{Pentagonal tilings from binary matrices}\label{fig:matrices}
\end{figure}

\begin{table}[!htbp]
\centering
\caption{Realizations of the eight full wallpaper groups}\label{tab:witnesses}
\small
\renewcommand{\arraystretch}{1.10}
\setlength{\arraycolsep}{3pt}
\begin{tabularx}{\linewidth}{@{}cYccc@{}}\toprule
Full group & Periodic input & Point group & Mirror directions & Primitive counts $(C,P)$\\\midrule
$p1$  & $(1,1,2,3)$ & $C_1$ & $0$ & $(8,6)$\\
$p2$  & $(1,1,1,2)$ & $C_2$ & $0$ & $(8,2)$\\
$pg$  & $(1,1,2,2)$ & $\langle s\rangle$ & $0$ & $(8,4)$\\
$pgg$ & $(2)$ & $D_2$ & $0$ & $(4,4)$\\
$p4$  & $x_{pq}=1_{q\equiv 2p\pmod{5}}$ & $C_4$ & $0$ & $(20,8)$\\
$p4g$ & $\begin{pmatrix}1&0\\0&1\end{pmatrix}$ & $D_4$ & $2$ & $(8,4)$\\
$cmm$ & $\begin{pmatrix}1&1&0&0\\0&0&1&1\end{pmatrix}$ & $D_2$ & $2$ & $(16,10)$\\
$cm$  & Matrix in Appendix~\ref{app:verification} & $\langle s\rangle$ & $1$ & $(72,36)$\\\bottomrule
\end{tabularx}
\end{table}
Here $C_k$ is the cyclic rotation group of order $k$ and $s$ is a linear reflection. The groups $cm$ and $cmm$ have centered rectangular translation lattices. In Figures~\ref{fig:words} and~\ref{fig:matrices}, blue-gray marks Cairo tiles and pale ochre marks prismatic tiles. Red dashed lines bound the input period cells.


\FloatBarrier
\section{Honeycomb labels and quotients}\label{sec:honeycomb}
Let $T$ be the square--triangle tiling underlying the $p4$ example in Figure~\ref{fig:matrices}. Section~\ref{app:topology} identifies the missing seven-face quotient as Heawood's torus map and realizes it as the $E$-restricted dual of $T$ modulo its full translation lattice. Figure~\ref{fig:seven-face-honeycomb} shows this quotient in standard honeycomb coordinates, whose period vectors generally differ from those of $T$. We first characterize the edge labels for HS tilings, including those with a single vertex type. Here $h$ counts dual hexagons, and $C,P$ count the two vertex types.

\subsection{Honeycomb labels, reconstruction, and the facewise criterion}
We first consider periodic edge-to-edge tilings by unit squares and unit equilateral triangles. Fix a rank-two period lattice $\Lambda$, and write $F_4$ and $F_3$ for the numbers of squares and triangles in the corresponding period cell.

We use Soto S\'anchez's restricted dual~\cite{soto}. The triangle edge directions have two possible classes, $E$ and $L$, offset by $30^\circ$. Assume that a triangle occurs and choose $E$ nonempty. A dual edge joins successive $E$ centers along a common normal, crossing $\xi_e$ squares through opposite sides. Its length is $\xi_e+\frac{1}{\sqrt3}$. We take the quotient of the standard honeycomb by a finite-index translation sublattice, retaining its torus embedding, cyclic orders, and half-edge pairings.

For successive labels $(a,b,c,d,e,f')$ on a dual face $f$, Soto's closure equations are
\begin{equation}\label{hs:closure}
 a+b=d+e,\qquad b+c=e+f'.
\end{equation}
Removing the square strips and corners of $E$ triangles leaves a region $P_f$ in the unit triangular lattice with side lengths given by the six labels. Write
\[
 B_f=a+b+c+d+e+f',\qquad N_f=(a+b+c)^2-a^2-c^2-e^2 .
\]
Soto's area formula~\cite{soto} counts the unit triangles in $P_f$ by $N_f$. A segment has $N_f=0$ and is traversed twice in $B_f$.

Soto reconstructs tilings from these labels by placing square strips along the dual edges and triangulating the residual regions~\cite{soto}.

\begin{theorem}[Global reconstruction]\label{hs:realization}\label{hs:sec:global}
Let $G$ be a finite-index translation quotient of the standard honeycomb with its oriented cellular embedding and half-edge occurrences. Nonnegative integer edge labels $\xi_e$ satisfying \eqref{hs:closure} on each face determine, up to Euclidean isometry, a doubly periodic edge-to-edge tiling by unit squares and unit equilateral triangles. Modulo the induced period lattice, its $E$-restricted dual is isomorphic to $G$ as a labeled cell decomposition. Each edge of the reconstructed dual lying over $e\in E(G)$ has length $\xi_e+\frac{1}{\sqrt3}$ and crosses $\xi_e$ squares. The induced period lattice may be a proper sublattice of the full translation lattice.
\end{theorem}
\begin{proof}
Fix a face and set $\delta=\frac{1}{\sqrt3}$. Let the six unit directions $u_i$ turn through $60^\circ$ at each step. The closed chain with edge vectors $\xi_i u_i$ bounds a convex region $P$, possibly a segment or a point. Take its Minkowski sum with the regular hexagon $H_0$ having side length $\delta$ and sides in the same directions. The sum $P+H_0$ is a hexagon with interior angles $120^\circ$ and side lengths $\xi_i+\delta>0$.

Glue paired sides with reversed orientations. Each vertex link is a circle of three $120^\circ$ sectors, counted by half-edge occurrence even under self-identification. The resulting compact flat torus therefore lifts to an edge-to-edge tiling of the Euclidean plane, with a rank-two translation lattice as deck group.

The apothem of $H_0$ is $\frac12$. Projection onto $P$ partitions the added layer into half-unit-wide rectangles along its sides and kites in the $60^\circ$ sectors of its outward normal cones. For unit normals $n_-,n_+$ bounding a sector at $p$, the kite has vertices $p$, $p+\frac12n_-$, $p+r$, and $p+\frac12n_+$, where $r\cdot n_\pm=\frac12$ and $|r|=\delta$. These are one vertex, two side midpoints, and the center of a unit equilateral triangle. Zero-length sides give adjacent kites at the same vertex. For a segment the rectangles lie on its two sides and the kites at its ends. For a point the six kites partition $H_0$.

At each dual vertex three kites form a unit $E$ triangle. Along each dual edge the two end triangles occupy length $\frac{\delta}{2}$ apiece, so the paired half-strips form exactly $\xi_e$ unit squares. For $\xi_e=0$ the end triangles share an edge. The integral sides of $P$ bound its unit $L$-triangle subdivision whenever $P$ has positive area. Subdivision points match across paired edges. The face shapes, subdivisions, and edge pairings thus determine the tiling up to isometry and are preserved by the deck translations.
\end{proof}

The periods of the reconstructed tiling generally differ from those of the auxiliary standard honeycomb. Define the defect of a face by
\[
 J_f=\frac{N_f-B_f+2}{2}.
\]
\begin{theorem}[A quadratic criterion for HS tilings]\label{hs:criterion}
The reconstruction in Theorem~\ref{hs:realization} is an HS tiling if and only if every face satisfies
\begin{equation}\label{hs:criterionformula}
 \boxed{\ (a+b+c)^2-a^2-c^2-e^2=a+b+c+d+e+f'-2.\ }
\end{equation}
In the period cell of the reconstructed tiling corresponding to $G$, let $n_6$ and $n_4$ count the vertices incident to six triangles and those incident to four squares, respectively. Then
\[
 n_6=\sum_f\max(J_f,0),\qquad n_4=\sum_f\max(-J_f,0).
\]
\end{theorem}
\begin{proof}
Restricted dual edges pass through triangle centers, square centers, and side midpoints. They avoid every vertex of the original tiling, so each such vertex lies in the interior of a unique dual face. The inner side of each square strip meets $P_f$ along a row of unit edges, and each $E$ triangle corner meets $P_f$ at a lattice point. Together with the unit $L$ triangles when $P_f$ has positive area, these subdivisions identify the original vertices in the dual face with the lattice points of $P_f$. If a face is incident to itself in the quotient, make the assignment in the plane first and then count up to period translations.

Suppose $P_f$ has positive area. Each interior lattice point is surrounded by six $L$ triangles. A boundary lattice point lies in the interior of a straight side, at a $120^\circ$ corner, or at a $60^\circ$ corner. In these three cases it is incident to $3,2,1$ triangles of class $L$ and $0,1,2$ triangles of class $E$, respectively, and to two squares in each case. The $60^\circ$ corners arise when a side of length zero merges two corners. If two consecutive sides had length zero, the remaining directions would lie in a closed half-plane. Closure would then allow positive lengths only along a pair of opposite sides, contrary to the assumption of positive area. Thus all boundary lattice points have HS type. Write $I_f$ and $E_i$ for the numbers of interior lattice points and interior edges of the triangular subdivision. There are $B_f$ boundary lattice points and $B_f$ boundary unit edges. Euler's formula and the count of triangle-edge incidences give
\[
 I_f-E_i+N_f=1,\qquad 3N_f=2E_i+B_f,
 \qquad J_f=I_f .
\]

If $P_f$ is a segment of length $m\ge1$, its two nonzero sides have equal length and opposite directions. Each endpoint is incident to three $E$ triangles and two squares, and each of the other $m-1$ lattice points is incident to four squares. Thus $N_f=0$, $B_f=2m$, and $J_f=1-m$. If $P_f$ is a point, all six labels vanish. Six $E$ triangle corners meet at that point, and $J_f=1$. A single face therefore contains at most one of the two defect types. Summing over the faces gives the stated counts. Both defect types are absent exactly when every $J_f$ vanishes.
\end{proof}

At a vertex with $s$ squares and $t$ triangles, $3s+2t=12$ gives $(s,t)=(4,0),(2,3),(0,6)$. Let $n_5$ count the middle type. From $4F_4=4n_4+2n_5$ and $3F_3=3n_5+6n_6$ we obtain
\[
 F_3-2F_4=2(n_6-n_4)=2\sum_fJ_f.
\]
Thus $F_3=2F_4$ implies the HS condition if one defect type is absent. For an $h$-face labeled quotient, Soto's tile counts~\cite{soto} are $F_3=2h+\sum_fN_f$ and $F_4=\sum_e\xi(e)=\frac12\sum_fB_f$.

\noindent\textbf{A six-tile counterexample.}
Alternate strips of two rows of unit squares with strips of two rows of unit equilateral triangles, as shown below. The periods $(1,0)$ and $(0,2+\sqrt3)$ give a cell with $F_4=2$ and $F_3=4$.

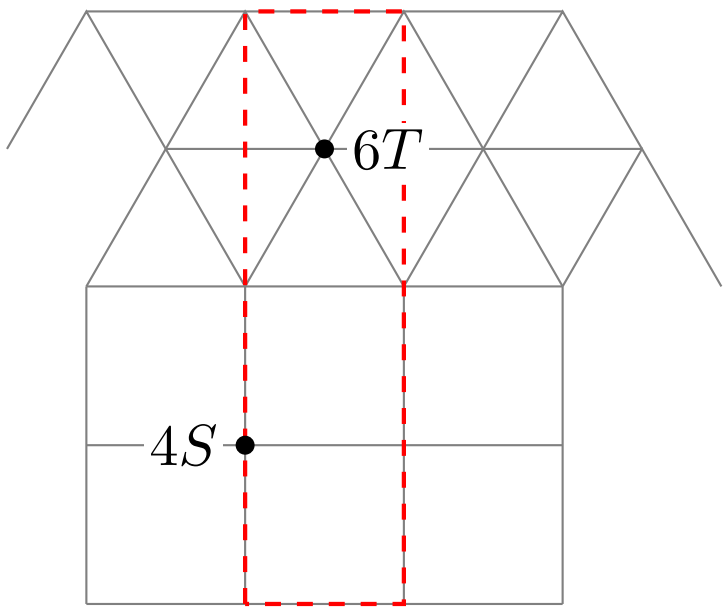
\begin{center}
\begin{tikzpicture}[scale=1.05]
\pgfmathsetmacro{\t}{sqrt(3)/2}
\pgfmathsetmacro{\H}{2+sqrt(3)}
\foreach \k in {-1,0,1,2} {
 \draw[gray] (\k,0)--(\k,2);
 \draw[gray] (\k,2)--({\k+.5},{2+\t})--({\k+1},2);
 \draw[gray] ({\k+.5},{2+\t})--(\k,\H)--({\k-.5},{2+\t});
}
\foreach \y in {0,1,2} {\draw[gray] (-1,\y)--(2,\y);}
\draw[gray] (-.5,{2+\t})--(2.5,{2+\t});
\draw[gray] (-1,\H)--(2,\H);
\draw[red,dashed,thick] (0,0) rectangle (1,\H);
\fill (0,1) circle(1.7pt) node[left,xshift=-4pt,fill=white,inner sep=1pt] {$4S$};
\fill (.5,{2+\t}) circle(1.7pt) node[right,xshift=4pt,fill=white,inner sep=1pt] {$6T$};
\node at (.5,-.4) {The two defect types in a six-tile period cell};
\end{tikzpicture}
\end{center}

The two residual regions are a point and a segment of length two, with defects $1$ and $-1$, respectively.

\Needspace{12\baselineskip}
\subsection{Admissible labelings and tile counts}
We first solve the integer equation for a single face. The dihedral group $D_6$ of a hexagon acts on the labels by cyclic permutations and reversal.
\begin{theorem}\label{hs:templates}
A nonnegative integer sextuple satisfying \eqref{hs:closure} satisfies $N=B-2$ if and only if, up to the action of $D_6$, it has one of the following forms.
\[
 \begin{gathered}
 I_m=(1,m,0,1,m,0),\quad Q_m=(1,m,1,0,m+1,0)\quad(m\ge0),\\
 T_2=(2,0,2,0,2,0).
 \end{gathered}
\]
The element of $D_6$ carrying a given template to a specified sextuple need not be unique.
\end{theorem}
\begin{proof}
If all six labels are positive, subtracting one from each leaves a closed chain with nonnegative labels and area count $N'\ge0$. The closure equations give $N=N'+2B-6$. Thus $N-B+2=N'+B-4\ge2$. We may therefore rotate the labels so that $a=0$. Setting $x=e,y=d,z=c$, the closure equations give $(a,b,c,d,e,f')=(0,x+y,z,y,x,y+z)$ and
\[
 N-B+2=2xz+2(y-1)(x+z)+(y-1)(y-2).
\]
If $y=0$, the right-hand side is $2(x-1)(z-1)$, so $x=1$ or $z=1$ and we obtain $I_m$. If $y=1$, the equation is $xz=0$, which gives $Q_m$. If $y=2$, the only solution is $x=z=0$, giving $T_2$. For $y\ge3$, the right-hand side is strictly positive. Substitution verifies the converse for each template.
\end{proof}

\noindent\begin{minipage}{\linewidth}
\centering\small
\captionof{table}{Residual regions satisfying $N=B-2$}\label{tab:hs-residuals}
\begin{tabularx}{\linewidth}{@{}cYc@{}}
\toprule
Template & Residual region & $(B,N)$\\
\midrule
$I_0$ & Unit segment & $(2,0)$\\
$I_m,\ m\ge1$ & Parallelogram with adjacent sides $1$ and $m$ & $(2m+2,2m)$\\
$Q_0$ & Unit equilateral triangle & $(3,1)$\\
$Q_m,\ m\ge1$ & Isosceles trapezoid with legs $1$ and bases $m$ and $m+1$ & $(2m+3,2m+1)$\\
$T_2$ & Equilateral triangle of side length $2$ & $(6,4)$\\
\bottomrule
\end{tabularx}
\end{minipage}
\par\smallskip

Table~\ref{tab:hs-residuals} shows that the face equation allows two types of triangular residual regions. To determine which templates are globally admissible, we use the components of the reconstructed tilings.

\begin{theorem}\label{hs:necessity}\label{hs:sec:necessity}\label{hs:components}
Let $T$ be a periodic HS tiling containing a C-type vertex. Both restricted duals tile the plane edge to edge by convex equiangular hexagons. Modulo any period lattice of $T$, each is combinatorially a translation quotient of the standard honeycomb. In either dual, the positive-area residual regions are precisely the edge-connected components of triangles of the other direction class. Across both duals, the unit-segment residual regions are exactly the edges shared by two squares, each occurring once.
\end{theorem}
\begin{proof}
Both triangle classes occur at a C-type vertex. For either class, Soto's restricted dual is a connected tiling by equiangular hexagons~\cite{soto}. Lemma~\ref{grid} gives finite square chains and finite quadrilateral strips of triangles.

Cutting along the $E$ dual divides each $E$ triangle into three corners and each square into two halves, leaving the $L$ triangles intact. The uncut unit side of each half-square meets either an $L$ triangle or the uncut unit side of another half-square. In the first case, the half-square belongs to the outer strip of its $L$ component. Where two half-squares in the outer strip meet along a segment of length $\frac12$, their uncut unit sides both abut $L$ triangles, since three squares cannot meet at a vertex. The incident $L$ sectors are contiguous and belong to the same component.

At a C-type vertex, the $E$ corners attach to the unique $L$ sector. At a P-type vertex, the three triangles have the same direction class. If the class is $L$, their component receives the neighboring half-squares. If it is $E$, the corners join the half-squares along the edge shared by two squares. Thus each complementary region consists of an $L$ component or a square--square edge together with its attached half-squares and corners. The residual region is the entire $L$ component or the unit segment, respectively.

Both endpoints of a square--square edge have P-type stars with parallel triangle sides, hence the same direction class. The centers of the three triangles incident to each endpoint are vertices of the same $I_0$ face in that restricted dual. An edge of the other dual crosses the segment at its midpoint. This accounts for each shared square edge exactly once across the two duals.

Modulo any period lattice, retain each occurrence of an identified boundary half-edge. Replacing the dual hexagons by regular unit hexagons gives a flat torus, since three $120^\circ$ angles meet at each vertex. Its universal cover is the standard honeycomb, with the deck transformations acting by translations.
\end{proof}

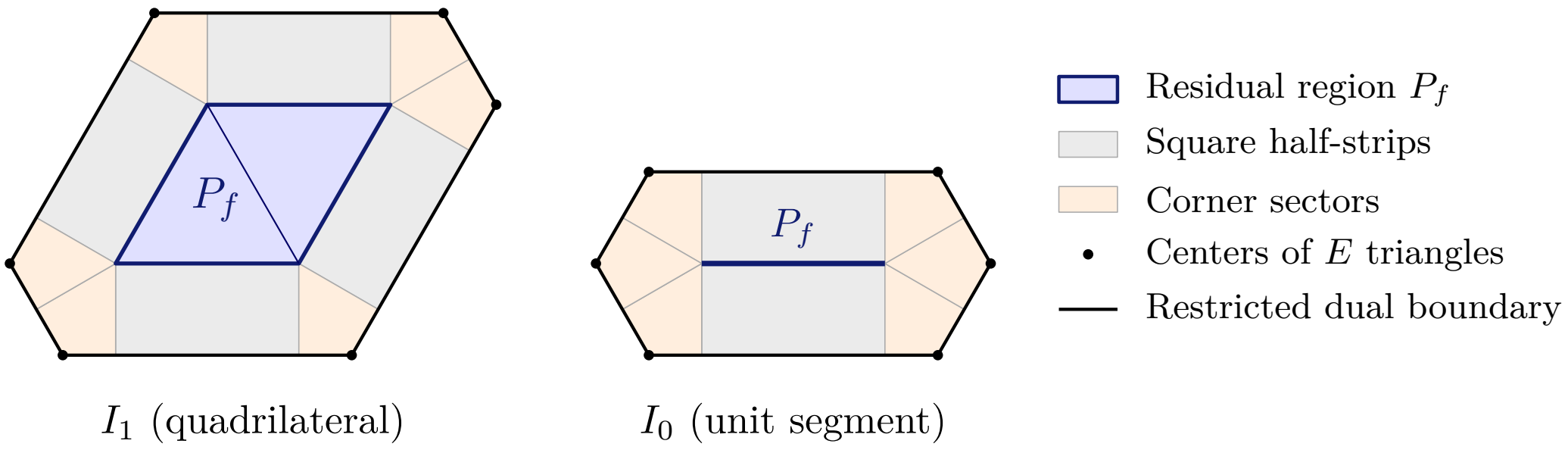
\begin{figure}[htbp]\centering
\begin{tikzpicture}[scale=1.6,line join=round]
\foreach \panel in {0,1} {
  \begin{scope}[xshift={\panel*3.2cm}]
    \coordinate (P0) at (0,0);
    \coordinate (P1) at (1,0);
    \ifnum\panel=0
      \coordinate (P2) at (1.5,{sqrt(3)/2});
      \coordinate (P3) at (1.5,{sqrt(3)/2});
      \coordinate (P4) at (.5,{sqrt(3)/2});
      \coordinate (P5) at (0,0);
      \fill[blue!12] (P0)--(P1)--(P2)--(P3)--(P4)--(P5)--cycle;
    \else
      \coordinate (P2) at (1,0);
      \coordinate (P3) at (1,0);
      \coordinate (P4) at (0,0);
      \coordinate (P5) at (0,0);
    \fi
    \foreach \i in {0,...,5} {
      \pgfmathtruncatemacro{\j}{mod(\i+1,6)}
      \begin{scope}[shift={(P\i)}]
        \coordinate (H\i) at
          ({cos(60*\i-120)/sqrt(3)},{sin(60*\i-120)/sqrt(3)});
        \coordinate (N\i) at
          ({sin(60*\i)/2},{-cos(60*\i)/2});
        \coordinate (Q\i) at
          ({sin(60*\i-60)/2},{-cos(60*\i-60)/2});
      \end{scope}
      \begin{scope}[shift={(P\j)}]
        \coordinate (M\i) at
          ({sin(60*\i)/2},{-cos(60*\i)/2});
      \end{scope}
      \filldraw[fill=gray!16,draw=gray!65,line width=.3pt]
        (P\i)--(P\j)--(M\i)--(N\i)--cycle;
      \filldraw[fill=orange!13,draw=gray!65,line width=.3pt]
        (P\i)--(Q\i)--(H\i)--(N\i)--cycle;
    }
    \draw[thick] (H0)--(H1)--(H2)--(H3)--(H4)--(H5)--cycle;
    \foreach \i in {0,...,5} {\fill (H\i) circle(.8pt);}
    \ifnum\panel=0
      \draw[residualoutline,line width=1pt] (P0)--(P1)--(P2)--(P4)--cycle;
      \draw[blue!40!black,thin] (P1)--(P4);
      \node[residualoutline] at (.55,.35) {$P_f$};
      \node[font=\small] at (.75,-.87) {$I_1$ (quadrilateral)};
    \else
      \draw[residualoutline,line width=1.35pt] (P0)--(P1);
      \node[residualoutline,above,font=\small] at (.5,0) {$P_f$};
      \node[font=\small] at (.5,-.87) {$I_0$ (unit segment)};
    \fi
  \end{scope}
}
\begin{scope}[shift={(5.15,.95)}]
  \filldraw[fill=blue!12,draw=residualoutline,line width=.85pt]
    (0,-.07) rectangle (.32,.07);
  \filldraw[fill=gray!16,draw=gray!65,line width=.3pt]
    (0,-.37) rectangle (.32,-.23);
  \filldraw[fill=orange!13,draw=gray!65,line width=.3pt]
    (0,-.67) rectangle (.32,-.53);
  \fill (.16,-.90) circle (.8pt);
  \draw[thick] (0,-1.20)--(.32,-1.20);
  \foreach \y/\legendtext in {
    0/{Residual region $P_f$},
    -.30/{Square half-strips},
    -.60/{Corner sectors},
    -.90/{Centers of $E$ triangles},
    -1.20/{Restricted dual boundary}
  } {
    \node[anchor=west,font=\footnotesize,inner sep=0pt] at (.47,\y) {\legendtext};
  }
\end{scope}
\end{tikzpicture}
\caption{Restricted dual faces with labels of type $I_1$ and $I_0$}\label{fig:hs-partition}
\end{figure}
In Figure~\ref{fig:hs-partition}, corners and half-strips combine with those in adjacent faces to form whole tiles. The unit segment in the $I_0$ panel is an edge shared by two squares of the original tiling.

\Needspace{12\baselineskip}
\begin{theorem}\label{hs:affine}\label{hs:completeparam}
For an $h$-face translation quotient $G$ of the standard honeycomb, let $\mathcal X_G$ consist of the nonnegative integer edge labelings satisfying \eqref{hs:closure} and \eqref{hs:criterionformula} on each face. Up to cyclic permutation and reversal, only the templates $I_m$ with $m\ge0$ and $Q_m$ with $m\ge1$ occur. The set $\mathcal X_G$ is a union of at most $12^h$ affine families of the form
\begin{equation}\label{hs:cone}
 \left\{\alpha+\sum_{j=1}^{q}t_jv_j:\ t_j\in\mathbb Z_{\ge0}\right\}.
\end{equation}
Here $\alpha$ is a nonnegative integer vector, and the $v_j$ are nonzero binary vectors with pairwise disjoint supports. Each support consists of the edges crossed by a closed path through opposite sides of faces, with parallel paths within each family. These labelings reconstruct to periodic HS tilings and, as $G$ varies, realize every periodic mixed HS tiling.
\end{theorem}
\begin{proof}
By Theorems~\ref{hs:realization} and \ref{hs:criterion}, each labeling in $\mathcal X_G$ reconstructs to an HS tiling. If a triangular residual region of type $Q_0$ or $T_2$ occurs, a vertex at one of its acute corners is incident to both $E$ and $L$ triangles and is therefore of type C. By Theorem~\ref{hs:necessity}, the residual region is an entire component of triangles joined along edges, contrary to the quadrilateral conclusion in Lemma~\ref{grid}. The other two template families satisfy the local equation, so their labels need only agree along shared edges.

An $I$-template has three choices for the opposite pair carrying $m_f$ and two choices for the pair carrying the constant $1$. In a $Q$-template the side carrying $m_f$ determines the other five labels. Its neighbors carry $1$, its opposite side carries $m_f+1$, and the remaining sides carry $0$. Thus each template has at most six placements per face, giving at most $12^h$ choices in all.

Require $m_f\ge b_f$, where $b_f=0$ on $I$-faces and $b_f=1$ on $Q$-faces. The opposite variable sides have labels $m_f+\varepsilon$ with $\varepsilon\in\{0,1\}$ and remain variable when their labels vanish. The other labels are constant. Each shared edge imposes a fixed difference, a fixed value, or equality of constants. Within each component of the difference-constraint multigraph, a spanning tree gives $m_f=u+d_f$, and the remaining edges test cycle consistency. A self-identification of two variable sides requires equal offsets \(\varepsilon\). Gluing a variable side to a constant fixes its value. Inconsistent cycles or conflicting constants give an empty family.

In a component with a fixed value, that value determines $u$, and all other fixed values and lower bounds must hold. In a free component the only condition is $u\ge L=\max_f(b_f-d_f)$, so $u=L+t_j$ gives \eqref{hs:cone}. The parameter $t_j$ raises the labels on the component's nonempty set of variable edges. Distinct components have disjoint edge sets, so the $v_j$ have disjoint supports and the parameters within a family are unique. Distinct families may intersect. When $q=0$, the family consists of a single label vector.

In a free component, every variable side pairs with another variable side, giving a connected $2$-regular multigraph that may be a loop or a two-edge cycle. Joining the opposite side midpoints of each face by a diameter yields pairwise disjoint closed geodesics on the flat honeycomb torus. A lift of one traversal is a nonconstant straight segment, so each geodesic is essential. The torus intersection pairing forces them to be parallel. Conversely, as $G$ varies, every periodic mixed HS tiling arises in this way by Theorem~\ref{hs:necessity}.
\end{proof}

\Needspace{13\baselineskip}
\begin{theorem}\label{hs:counts}\label{hs:mixedfilter}
For a labeling $\xi\in\mathcal X_G$ of an $h$-face $E$-dual quotient $G$, set $p_\xi=\#\{e\in E(G):\xi(e)>0\}$ and $S=\sum_{e\in E(G)}\xi(e)$. Let $\ell$ count the complementary dual faces in the same period cell, with $\ell=0$ when every vertex has type P. Then
\begin{equation}\label{hs:onegraph}
 \boxed{\ C=4(p_\xi-h),\qquad P=2S-4(p_\xi-h),\qquad \ell=S-h.\ }
\end{equation}

If C-type vertices occur, let $\lambda$ be the complementary labeling and let $p_\lambda$ count its positively labeled edges. Set $k=\frac{C}{4}$ and let $D_E,D_L$ count the unit-segment residual regions in the respective duals. Then
\begin{align}
 S&=h+\ell=\sum_e\xi(e)=\sum_e\lambda(e),\notag\\
 k&=p_\xi-h=p_\lambda-\ell,\notag\\
 D_E&=h-k=\sum_e(\lambda(e)-1)_+,\quad
 D_L=\ell-k=\sum_e(\xi(e)-1)_+,\notag\\
 P&=2(D_E+D_L)=2(h+\ell-2k).\label{hs:P}
\end{align}
\end{theorem}
\begin{proof}
Each square is crossed by exactly one $E$ dual edge, so $F_4=S$. Counting incidences at the HS vertices gives $F_3=2S$ and $C+P=2S$. Let $q$ be the number of positive-area residual regions in the $E$ dual. All four corners of a quadrilateral residual region have type C. Its interior side points and the endpoints of a unit-segment region have type P. Each original vertex is assigned to just one face, so $C=4q$. Each quadrilateral template has four positive label positions and a unit-segment template has two. Hence $2p_\xi=4q+2(h-q)$, giving $q=p_\xi-h$. There are $2h$ triangles of class $\mathrm E$, so there are $2(S-h)$ in the other class. If every vertex has type P, all residual regions have type $I_0$, $p_\xi=S=h$, and the complementary class is empty. This gives the single-dual formulas.

If C-type vertices occur, Theorem~\ref{hs:necessity} gives the complementary dual for the same period lattice. It has $2\ell$ vertices, the number of triangles in the other class. The same count in the complementary dual gives $p_\lambda-\ell=k$ and the same label sum $S$, so $D_E=h-k=S-p_\lambda$ and $D_L=\ell-k=S-p_\xi$. Each P-type star determines one edge shared by two squares. Each such edge has two P-type endpoints. The correspondence between these edges and the unit-segment residual regions gives \eqref{hs:P}.
\end{proof}

By \eqref{hs:onegraph}, the conditions $C>0$ and $P>0$ for a mixed tiling are equivalent to $p_\xi>h$ and $S>2(p_\xi-h)$.

In Soto's one-face quotient~\cite{soto}, opposite sides are identified, so only the templates $I_k$ apply and the HS labelings are precisely the permutations of $(0,1,k)$ for $k\ge0$. By \eqref{hs:onegraph}, the resulting tiling is mixed exactly when $k\ge2$.

The counts hold for the chosen period cell, including nonprimitive cells. With a fixed number $h$ of $E$-dual faces, $C\le4h$ although the labels can grow without bound. In an affine family, if each free parameter is at least one, the support of the labeling is fixed. On this part of the family, $C$ is constant and $P=2S-C$.

Admissible honeycomb labels for a mixed tiling yield a matrix or periodic word via reconstruction and the checkerboard reduction of Lemma~\ref{grid} and Theorem~\ref{realrigidity}, and either representation yields admissible honeycomb labels via the restricted dual in Theorem~\ref{hs:necessity}. A tiling can have several honeycomb representations, since the parameters depend on the coordinates, period cell, and triangle direction class. Section~\ref{sec:exclusion} gives the criteria for finding the full symmetry group.

\subsection{Enumeration and a primitive seven-face quotient}\label{app:topology}
Set $e_1=1$ and $e_2=e^{i\frac{\pi}{3}}$, and write $(x,y)$ for $xe_1+ye_2$. The full translation lattice of the standard honeycomb is
\[
 \begin{aligned}
 H&=\{(x,y)\in\mathbb Z^2:x-y\equiv0\pmod3\}\\
  &=\mathbb Zu+\mathbb Zv,\qquad u=(1,1),\quad v=(-1,2).
 \end{aligned}
\]
The vectors $u,v$ have equal length and meet at $60^\circ$. For a finite-index sublattice $L\le H$, the honeycomb quotient has $h=[H:L]$ faces. Isomorphisms of cell structures preserve face--edge incidences with multiplicity and the cyclic orders of boundary half-edges up to simultaneous reversal on all faces.

Two honeycomb quotients are isomorphic as cell decompositions exactly when their period lattices lie in the same $D_6$ orbit. A quotient isomorphism lifts to a planar honeycomb automorphism, determined on successive neighboring faces by its action on one regular hexagon. The resulting isometry has linear part in $D_6$ carrying one period lattice onto the other. Conversely, each such element of $D_6$ is realized by a honeycomb symmetry that descends to the quotient.

Writing the period vectors as rows, Soto~\cite{soto} gives
\begin{equation}\label{top:sotoparam}
 T=\begin{pmatrix}3k_1+k_3&k_3\\0&3k_2\end{pmatrix},
 \qquad h=(3k_1+k_3)k_2.
\end{equation}
Soto takes $k_1,k_3\in\mathbb Z_{\ge0}$ and $k_2\in\mathbb Z_{>0}$, with $3k_1+k_3>0$ and $k_3<3k_2$ in the reduced basis. When $k_3=0$, he takes $k_1\ge k_2$ to identify lattices related by reflection. His list for prime face counts gives the two row bases
\[
 T_{1,h}=\begin{pmatrix}1&1\\0&3h\end{pmatrix},\qquad
 T_{2,h}=\begin{pmatrix}h&h\bmod3\\0&3\end{pmatrix}.
\]
For $h=7$, write $L_1,L_2$ for the corresponding period lattices.

\begin{proposition}\label{top:missing}
The lattice
\[
 L_*=\mathbb Za+\mathbb Zb,\qquad a=(1,4),\qquad b=(-4,5)
\]
gives a seven-face honeycomb quotient. Its flat torus and its honeycomb cell decomposition are, respectively, nonisometric and nonisomorphic to those of either quotient by $L_1$ or $L_2$.
\end{proposition}
\begin{proof}
We have $a,b\in H$ and $\det(a,b)=21$, so $[H:L_*]=7$. Since $b+4a=(0,21)$, a reduced row basis is $(1,4),(0,21)$. Substitution in \eqref{top:sotoparam} gives $k_3=4$, $k_2=7$, and $k_1=-1$. The restriction $k_1\ge 0$ therefore excludes this valid row basis.

The squared norm is $Q(x,y)=x^2+xy+y^2$. Since $|ma+nb|^2=21(m^2+mn+n^2)$, the minimum nonzero squared length in $L_*$ is $21$. In $L_1$ it is $3$, attained by the shortest vector $u$ of $H$. In $L_2$, vectors with $x=0$ are multiples of $(0,3)$, and those with $x\ne0$ have $|x|\ge7$ and $Q(x,y)\ge\frac{3x^2}{4}>9$. The minimum is therefore $9$. The three minima distinguish the flat tori by the lengths of their shortest nonconstant closed geodesics. They also distinguish the $D_6$ orbits, hence the quotient cell decompositions.
\end{proof}

In the basis $u,v$ we have $a=2u+v$ and $b=-u+3v$, the periods of Heawood's torus map $\{6,3\}_{2,1}$~\cite{coxeter}. Thus $L_*$ is the kernel of the surjection
\[
 H\longrightarrow\mathbb Z/7\mathbb Z,\qquad xu+yv\longmapsto x+5y.
\]
The six neighbor displacements $\pm u,\pm v,\pm(v-u)$ map to the six nonzero residue classes, giving the face-adjacency graph $K_7$.

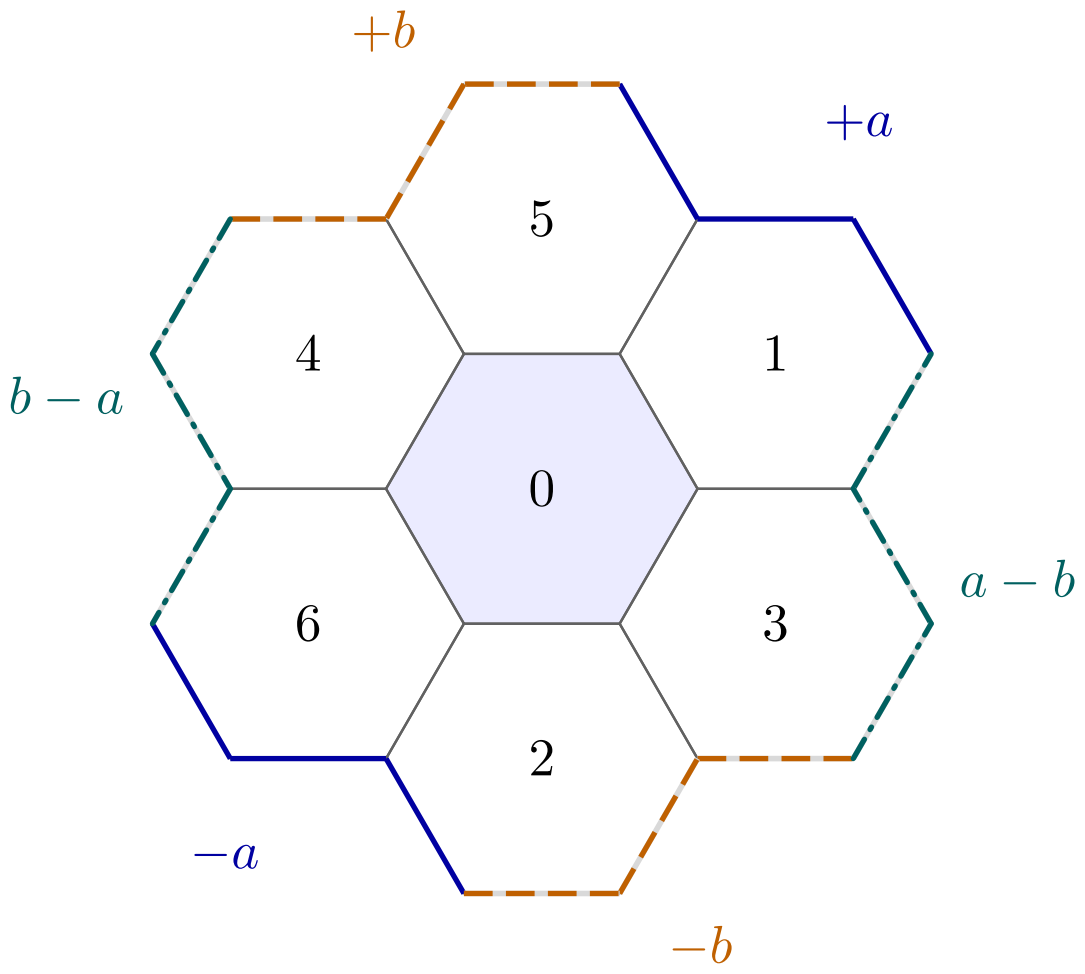
\begin{figure}[tbp]\centering
\begin{tikzpicture}[
  scale=1.03,
  line join=round,
  face outline/.style={draw=black!62,line width=.45pt},
  edge a/.style={draw=blue!63!black,line width=1pt,solid},
  edge b/.style={draw=orange!75!black,line width=1pt,dash pattern=on 5.4pt off 2.5pt,
    preaction={draw=black!15,solid,line width=1.05pt}},
  edge ab/.style={draw=teal!75!black,line width=1pt,line cap=round,
    dash pattern=on 4.2pt off 2.1pt on .55pt off 2.1pt,
    preaction={draw=black!15,solid,line width=1.05pt}},
  pair a/.style={text=blue!63!black},
  pair b/.style={text=orange!75!black},
  pair ab/.style={text=teal!75!black}
]
\foreach \face/\cx/\cy in {0/0/0,1/1/0,5/0/1,4/-1/1,6/-1/0,2/0/-1,3/1/-1}{
  \coordinate (face-\face) at ({1.5*\cx},{sqrt(3)*(.5*\cx+\cy)});
  \begin{scope}[shift={(face-\face)}]
    \ifnum\face=0
      \fill[blue!8] (0:1)--(60:1)--(120:1)--(180:1)--(240:1)--(300:1)--cycle;
    \fi
    \draw[face outline] (0:1)--(60:1)--(120:1)--(180:1)--(240:1)--(300:1)--cycle;
    \node[font=\small] at (0,0) {$\face$};
  \end{scope}
}

\foreach \face/\side/\pair in {
  1/0/a,1/1/a,5/0/a,6/3/a,6/4/a,2/3/a,
  5/1/b,5/2/b,4/1/b,3/4/b,2/5/b,2/4/b,
  1/5/ab,3/0/ab,3/5/ab,4/2/ab,4/3/ab,6/2/ab%
}{
  \pgfmathtruncatemacro{\startangle}{60*\side}
  \pgfmathtruncatemacro{\endangle}{60*(\side+1)}
  \begin{scope}[shift={(face-\face)}]
    \draw[edge \pair] (\startangle:1)--(\endangle:1);
  \end{scope}
}

\pgfmathsetmacro{\labelscale}{3.11/sqrt(21)}
\node[pair a,font=\small] at ({3*\labelscale},{2*sqrt(3)*\labelscale}) {$+a$};
\node[pair a,font=\small] at ({-3*\labelscale},{-2*sqrt(3)*\labelscale}) {$-a$};
\node[pair b,font=\small] at ({-1.5*\labelscale},{2.5*sqrt(3)*\labelscale}) {$+b$};
\node[pair b,font=\small] at ({1.5*\labelscale},{-2.5*sqrt(3)*\labelscale}) {$-b$};
\node[pair ab,font=\small] at ({-4.5*\labelscale},{.5*sqrt(3)*\labelscale}) {$b-a$};
\node[pair ab,font=\small] at ({4.5*\labelscale},{-.5*sqrt(3)*\labelscale}) {$a-b$};
\end{tikzpicture}
\caption{The seven-face honeycomb quotient}\label{fig:seven-face-honeycomb}
\end{figure}

Figure~\ref{fig:seven-face-honeycomb} uses a central face and its six neighbors as representatives. The numbers at the centers are residue classes. The outer boundary consists of six chains of three edges. Opposite chains with the same line style are identified by the indicated translation. The vectors $a,b$ are in the auxiliary coordinates of the standard honeycomb. The reconstructed tiling has its own Euclidean periods.

In the ambient triangular-lattice basis $(e_1,e_2)$, the Hermite row normal form of an index-$h$ sublattice of $H$ is
\[
 \begin{pmatrix}\alpha&\gamma\\0&\beta\end{pmatrix},
 \qquad \alpha,\beta>0,\quad \alpha\beta=3h,\quad 0\le\gamma<\beta .
\]
Membership of the two rows in $H$ gives $\gamma\equiv\alpha\pmod3$ and $3\mid\beta$. For each $\alpha\mid h$ there are $\frac{\beta}{3}=\frac{h}{\alpha}$ choices of $\gamma$, giving $\sigma_1(h)=\sum_{d\mid h}d$ sublattices. In particular $\gamma$ can exceed $\alpha$, making $k_1=\frac{\alpha-\gamma}{3}$ negative in \eqref{top:sotoparam}.

Bernstein, Sloane, and Wright~\cite{bsw} give three $D_6$ orbits of index-seven sublattices. By Proposition~\ref{top:missing}, $L_1,L_2,L_*$ represent all three.

To give a labeling on the quotient by $L_*$, take the two vertex classes of the honeycomb to be $H$ and $H+(1,0)$. The three edge directions from a vertex in the second class are
\[
 d_A=(0,1),\qquad d_B=(1,-1),\qquad d_C=(-1,0).
\]
Table~\ref{top:labels} gives seven representatives in the second class. Each undirected edge has exactly one endpoint in this class, so the table lists each of the twenty-one edges once. Extend the labels by the translations of $L_*$.

\begin{table}[tbp]\centering
\caption{The twenty-one edge labels for the quotient by $L_*$}\label{top:labels}
\small
\begin{tabularx}{\linewidth}{@{}YYYY@{}}
\toprule
Vertex coordinates & $d_A$ & $d_B$ & $d_C$\\
\midrule
$(1,0)$ &1&1&0\\
$(-1,1)$ &1&0&1\\
$(-2,0)$ &2&0&0\\
$(0,-1)$ &2&0&1\\
$(0,2)$ &1&0&0\\
$(-2,3)$ &1&0&1\\
$(-3,2)$ &1&0&1\\
\bottomrule
\end{tabularx}
\end{table}

\begin{theorem}\label{top:mixed}
The labels in Table~\ref{top:labels} reconstruct a periodic mixed HS tiling. Its primitive cell contains $14$ squares, $28$ triangles, $20$ C-type vertices, and $8$ P-type vertices. The quotient of its $E$-restricted dual by the full translation group of the tiling has seven faces.
\end{theorem}
\begin{proof}
Starting at each representative $v$ in Table~\ref{top:labels}, follow $d_A,-d_B,d_C,-d_A,d_B,-d_C$ around a face. Its center is $v+(-1,1)$, so the seven starting vertices give distinct faces.

Table~\ref{tab:seven-face-cycles} gives the face cycles up to cyclic permutation and reversal.

\noindent\begin{minipage}{\linewidth}
\centering\small\normalfont
\captionof{table}{Face cycles and multiplicities on the seven-face quotient}\label{tab:seven-face-cycles}
\begin{tabularx}{\linewidth}{@{}YYY@{}}\toprule
Template & Edge-label cycle & Multiplicity\\\midrule
$I_0$ & $(1,0,0,1,0,0)$ & $2$\\
$I_1$ & $(1,0,1,1,0,1)$ & $2$\\
$I_2$ & $(2,0,1,2,0,1)$ & $1$\\
$Q_1$ & $(2,0,1,1,1,0)$ & $2$\\\bottomrule
\end{tabularx}
\end{minipage}
\par\smallskip

By Theorem~\ref{hs:templates}, each face satisfies closure and $N=B-2$. Theorems~\ref{hs:realization} and~\ref{hs:criterion} give an HS tiling of the plane. The multiplicities of the labels $0,1,2$ are $9,10,2$, respectively, so $h=7$, $p_\xi=12$, and $S=14$. Equation~\eqref{hs:onegraph} gives $C=20$ and $P=8$, with $F_4=S=14$ and $F_3=2S=28$.

The full translation lattice $\Gamma$ of the labeling lies between $L_*$ and $H$. Since $[H:L_*]=7$ is prime, $\Gamma$ is either $L_*$ or $H$. In the latter case, each $H$-orbit of edges would contribute seven edges to the quotient by $L_*$. The label $2$ occurs twice there, so $\Gamma=L_*$.

Theorem~\ref{hs:realization} realizes each element of $L_*$ as a deck translation of the reconstructed tiling. Every translation of the tiling preserves the $E$-restricted dual, its labels, and the directions of its oriented edges, so it induces a translation of the standard honeycomb in $\Gamma=L_*$. It agrees with the corresponding deck translation at an $E$ triangle center and hence everywhere. Thus the seven-face quotient is taken with respect to the full translation group of the tiling.
\end{proof}

Computing the $E$-restricted dual of the $p4$ example over $\mathbb Q(\sqrt3)$ gives the labels in Table~\ref{top:labels} and the standard period basis $(9,-3),(4,1)$. Interchanging the two triangular-lattice coordinates gives $(-3,9),(1,4)$, which are $a+b,a$ and generate $L_*$.

A larger cell recovers every periodic input within the parameter range of \eqref{top:sotoparam}. For $[H:L]=h$, Lagrange's theorem gives $hH\subseteq L$. The sublattice
\[
 K=\mathbb Z(3h,0)+\mathbb Z(0,3h)\subseteq hH
\]
therefore preserves the labels. Its periods are parallel to the triangular-lattice coordinate axes and correspond to $k_1=k_2=h$, $k_3=0$. Since $[H:K]=3h^2$, an auxiliary cell with at most $3h^2$ faces always suffices.

The omission exhibited by this primitive mixed tiling concerns the list at fixed face count. The same tiling may occur in the enumeration through a larger cell, the complementary restricted dual, or another representation.

\FloatBarrier

\par\medskip
\noindent\textbf{Supplementary material.}
The exact-arithmetic verification programs, the eight construction inputs, reference outputs, and reproduction instructions are available in the private repository at \url{https://github.com/zzzj321/cairo-prismatic-tilings}.

\section*{Declaration of AI use}
OpenAI Codex assisted with mathematical exploration, computational verification, and preparation of the English manuscript and its LaTeX source. The authors are responsible for the mathematical statements, proofs, computations, and references.

\Needspace{4\baselineskip}

\begin{appendices}
\section{Construction data and symmetry checks}\label{app:verification}
\begingroup\fontsize{10.5}{13}\selectfont\renewcommand{\arraystretch}{1.1}
The $cm$ matrix used in Table~\ref{tab:witnesses} is
\[
 x=\begin{pmatrix}
1&1&0&1&0&0\\1&1&0&0&0&1\\0&1&1&0&0&1\\
1&0&0&1&1&0\\0&0&1&1&1&0\\0&0&1&0&1&1
\end{pmatrix}.
\]

\noindent\begin{minipage}{\linewidth}
\centering\small
\captionof{table}{Word periods and reversals}\label{tab:app-word-checks}
\renewcommand{\arraystretch}{1.1}
\begin{tabularx}{\linewidth}{@{}YYYY@{}}\toprule
Group & Word $(a_i)$ & Least period $N$ & Reversal residues $t$\\\midrule
$p1$  & $1123$ & $4$ & $\varnothing$\\
$p2$  & $1112$ & $4$ & $\{2\}$\\
$pg$  & $1122$ & $4$ & $\{1\}$\\
$pgg$ & $2$    & $1$ & $\{0\}$\\\bottomrule
\end{tabularx}
\end{minipage}
\par\smallskip

Table~\ref{tab:app-word-checks} lists $t$ modulo $N$ with $a_i=a_{t-i}$. The word actions in Section~\ref{sec:exclusion} give the full groups. In coarse vertex coordinates, the full translation lattice is $\ell\mathbb Z\times2\mathbb Z$, where $\ell=\operatorname{lcm}(N,2)$. Thus $C=2\ell$ and $P=2\sum_{0\le i<\ell}(a_i-1)$.

\noindent\begin{minipage}{\linewidth}
\centering\small
\captionof{table}{Matrix symmetries and translation lattice bases}\label{tab:app-matrix-checks}
\renewcommand{\arraystretch}{1.1}
\begin{tabularx}{\linewidth}{@{}cYYYc@{}}\toprule
Full group & Basis of $\Lambda_{\mathrm{tr}}$ & Offsets for $M=R$ & Axial reflection representatives & $[\Lambda_{\mathrm{tr}}:\Lambda_{\mathrm{cell}}]$\\\midrule
$p4$  & $(1,2),(0,5)$ & $b\equiv 2a-2\pmod 5$ & None & $5$\\
$p4g$ & $(1,1),(0,2)$ & $a+b\equiv1\pmod 2$ & $s_x,s_y$ at $(0,0)$ & $2$\\
$cmm$ & $(1,2),(0,4)$ & None & $s_x,s_y$ at $(0,0)$ & $2$\\
$cm$  & $(3,3),(0,6)$ & None & $s_x$ at $(0,0)$ & $2$\\\bottomrule
\end{tabularx}
\end{minipage}
\par\smallskip

In the offsets of \eqref{signedaction}, $\Lambda_{\mathrm{tr}}$ is the full translation lattice and $\Lambda_{\mathrm{cell}}=r\mathbb Z\times n\mathbb Z$ is the lattice of the input cell. If $v_1,v_2$ are the basis vectors in Table~\ref{tab:app-matrix-checks}, the index is $\frac{rn}{|\det(v_1,v_2)|}$. For $p4$, density $\frac15$ excludes orientation-reversing symmetries by Section~\ref{sec:exclusion}. For $p4g$, $\eta_{pq}=(-1)^{p+q}$, and Section~\ref{sec:exclusion} excludes diagonal reflections. For $cmm$, the unequal least pure periods $2$ and $4$ exclude interchanging the axes.

For $cm$, the identity $x_{5-p,q}=1-x_{pq}$ gives the $s_x$ reflection. Rows have least period six and fall into the cyclic-shift classes $\{0,3\}$, $\{1,4\}$, and $\{2,5\}$. In each class the rows differ by a shift of three, giving the basis in Table~\ref{tab:app-matrix-checks}.

\noindent\begin{minipage}{\linewidth}
\centering\small
\captionof{table}{Rowwise residue sets for the $cm$ reflection test}\label{tab:app-cm-check}
\renewcommand{\arraystretch}{1.1}
\begin{tabularx}{\linewidth}{@{}YYYYYYY@{}}\toprule
$p$ & $0$ & $1$ & $2$ & $3$ & $4$ & $5$\\\midrule
$T_p$ & $\{5\}$ & $\{3\}$ & $\{5\}$ & $\{5\}$ & $\{3\}$ & $\{5\}$\\\bottomrule
\end{tabularx}
\end{minipage}
\par\smallskip

An $s_y$ action would square to the translation $(2a,0)$, so $a\equiv0$ or $3\pmod6$. Composing with a translation reduces $a$ to zero. The residue $t=b-1$ must then belong to every set $T_p=\{t\in\mathbb Z/6\mathbb Z:x_{p,t-q}=1-x_{p,q}\text{ for all }q\}$. Table~\ref{tab:app-cm-check} gives $\bigcap_{p=0}^5 T_p=\varnothing$. A half-turn composed with the $s_x$ reflection would induce $s_y$. A quarter-turn squares to a half-turn, and a diagonal orientation-reversing symmetry composed with the $s_x$ reflection would give a quarter-turn.

The $2r\times 2n$ coarse cell of a nondegenerate admissible $r\times n$ matrix contains $C=4rn$ coarse vertices. Each even--even square chain has $e_{pq}+f_{pq}$ internal edges since $e_{pq}f_{pq}=0$. The odd--odd faces are unit squares. Counting both endpoints of each internal edge counts every P-type vertex once, so $P=2\sum_{p,q}(e_{pq}+f_{pq})=2(nA+rB)$. Division by the lattice index in Table~\ref{tab:app-matrix-checks} gives the primitive counts. The discrete check applies Proposition~\ref{groupcriterion} on a square cell of side $\operatorname{lcm}(r,n)$.
\par\endgroup

\end{appendices}

\begin{thebibliography}{99}
\bibitem{adams}
C. Adams, \emph{The Tiling Book: An Introduction to the Mathematical Theory of Tilings}, American Mathematical Society, Providence, RI, 2022.
\bibitem{bsw}
M. Bernstein, N. J. A. Sloane, and P. E. Wright, \emph{On sublattices of the hexagonal lattice}, Discrete Math. \textbf{170} (1997), 29--39. \url{https://doi.org/10.1016/0012-365X(95)00354-Y}.
\bibitem{berry}
J. Berry, M. Dannenberg, J. Liang, and Y. Zeng, \emph{Symmetries of Cairo-Prismatic Tilings}, Rose-Hulman Undergrad. Math. J. \textbf{17} (2016), no.~2, Article~3. \url{https://scholar.rose-hulman.edu/rhumj/vol17/iss2/3/}.
\bibitem{chung2012}
P. N. Chung, M. A. Fernandez, Y. Li, M. Mara, F. Morgan, I. R. Plata, N. Shah, L. Sordo Vieira, and E. Wikner, \emph{Isoperimetric pentagonal tilings}, Notices Amer. Math. Soc. \textbf{59} (2012), no. 5, 632--640. \url{https://doi.org/10.1090/noti838}.
\bibitem{connelly}
R. Connelly and W. Dickinson, \emph{Periodic planar disc packings}, Philos. Trans. Roy. Soc. A \textbf{372} (2014), Article~20120039. \url{https://doi.org/10.1098/rsta.2012.0039}.
\bibitem{coxeter}
H. S. M. Coxeter, \emph{Self-dual configurations and regular graphs}, Bull. Amer. Math. Soc. \textbf{56} (1950), 413--455. \url{https://doi.org/10.1090/S0002-9904-1950-09407-5}.
\bibitem{prasetyo}
D. A. B. Prasetyo, \emph{Pengubinan Cairo-Prismatic PMG}, SENDIKA, 2017. \url{https://www.usd.ac.id/detail_dosen.php?id=01557}.
\bibitem{roth}
J. Roth, \emph{Restricted square-triangle tilings}, Z. Kristallogr. \textbf{223} (2008), no.~11--12, 761--764. \url{https://doi.org/10.1524/zkri.2008.1049}.
\bibitem{gas}
S. Sabhapandit, I. Bena, and S. N. Majumdar, \emph{Statistics of the total number of collisions and the ordering time in a freely expanding hard-point gas}, J. Stat. Mech. (2008), P05012. \url{https://doi.org/10.1088/1742-5468/2008/05/P05012}.
\bibitem{shahvieira2011}
N. K. Shah and L. A. Sordo Vieira, \emph{Minimal Pentagonal Tilings}, abstract of a report talk, 8th Annual Young Mathematicians Conference, The Ohio State University, 2011, p.~26. \url{https://ymc.math.osu.edu/2011/docs/AbstractBooklet-comb-Aug-12.pdf}.
\bibitem{soto}
J. E. Soto S\'anchez, \emph{On Periodic Tilings with Regular Polygons}, Ph.D. thesis, IMPA, 2020. \url{https://chequesoto.info/docs/Tilings_JESotoS_hires.pdf}.
\end{thebibliography}
\end{document}